\documentclass[12pt]{amsart}
\usepackage{amssymb, amsfonts}
\usepackage{geometry}
\usepackage[colorlinks,citecolor=blue]{hyperref}
\numberwithin{equation}{section}
\theoremstyle{plain}
\newtheorem{theorem}{Theorem}[section]
\newtheorem{corollary}[theorem]{Corollary}
\newtheorem{proposition}[theorem]{Proposition}
\newtheorem{lemma}[theorem]{Lemma}
\newtheorem{conjecture}[theorem]{Conjecture}
\newtheorem{definition}[theorem]{Definition}
\theoremstyle{remark}
\newtheorem{remark}{Remark}[section]
\newtheorem{example}[remark]{Example}
\newtheorem{question}{Question}
\newcommand{\K}{\mathcal K}
\newcommand{\bl}{\bar\lambda}
\newcommand{\arx}[1]{\href{https://arxiv.org/abs/#1}{arXiv:#1}}
\begin{document}
\title{On the K\"ahler spectrum}
\hypersetup{pdftitle={On the Kaehler spectrum}}
\author{Vladimir Medvedev}
\address{Faculty of Mathematics, National Research University Higher School of Economics, 6 Usacheva Street, Moscow, 119048, Russian Federation}
\email{vomedvedev@hse.ru}
\begin{abstract}
Motivated by the conformal spectrum of Colbois and El Soufi, we introduce the K\"ahler spectrum of a closed complex manifold endowed with a K\"ahler class. We compute an initial segment of the spectrum for certain product classes. In contrast with the conformal spectrum, the gaps between the $n$-th powers of the normalized K\"ahler eigenvalues, where $n\ge2$ is the complex dimension, admit no positive lower bound uniform over K\"ahler classes, even on a fixed projective manifold of unit volume. We also obtain a restriction on the position in the spectrum of an eigenvalue attained by a smooth maximizing K\"ahler metric. We introduce two analogues of the Friedlander--Nadirashvili invariants. The volume-normalized invariants vanish in the presence of holomorphic maps of intermediate rank to projective space. On Fano manifolds we prove the converse. For degenerating classes along holomorphic fibrations over curves, we obtain an exact limit formula in terms of the conformal spectrum of the base. The invariants normalized by a mixed intersection with a fixed K\"ahler class are strictly positive in all complex dimensions. We relate the two families of invariants and compute the first mixed-intersection invariant on Hermitian symmetric spaces of compact type, where the K\"ahler--Einstein ray maximizes the first eigenvalue supremum under any fixed mixed-intersection normalization. We also show that the mixed-intersection invariants are neither universal nor invariant under smooth cobordism, even with the canonical reference ray on Fano manifolds. Finally, we study the infimum and supremum of these invariants as the complex structure varies.
\end{abstract}
\maketitle
\section{Introduction}

Let $(M^n,J)$ be a closed connected K\"ahler manifold of complex dimension $n\ge1$. Given a Riemannian metric $g$ on $M$, we denote by $\lambda_k(g)$ the $k$-th eigenvalue of the nonnegative Laplace operator $\Delta_g$ acting on functions, where the eigenvalues are counted with multiplicity:
\[
 0=\lambda_0(g)<\lambda_1(g)\le\lambda_2(g)\le\cdots\nearrow+\infty.
\]
We set $\bl_k(g)=\lambda_k(g)|M|_g^{1/n}$, where $|M|_g$ stands for the volume of $M$ with respect to $g$.

In K\"ahler geometry, a natural question is how large the Laplace eigenvalues can be when the K\"ahler class is fixed. Bourguignon, Li and Yau \cite{BLY} obtained an upper bound for $\lambda_1$ on projective manifolds and showed that the Fubini--Study metric maximizes $\lambda_1$ in its class on $\mathbb{CP}^n$. Arezzo, Ghigi and Loi \cite{AGL} proved the analogous result for complex Grassmannians. More generally, Biliotti and Ghigi \cite{BG} showed that on a Hermitian symmetric space of compact type the symmetric K\"ahler--Einstein metric maximizes $\lambda_1$ in its class.

For higher eigenvalues, Kokarev \cite{Kok} obtained upper bounds in terms of the K\"ahler class and the degree of a nonconstant holomorphic map to complex projective space. Recently, Yuan \cite{Yuan} proved that each Laplace eigenvalue is uniformly bounded above in every fixed K\"ahler class on an arbitrary closed K\"ahler manifold.

Apostolov, Jakobson and Kokarev \cite{AJK} studied critical points of $\lambda_k$ under variations within a fixed K\"ahler class. Narita \cite{Narita} allowed the class to vary while keeping the volume and complex structure fixed. In complex dimension one, Liu \cite{Liu} compared the spectra of two metrics of equal area on a compact Riemann surface in terms of the oscillation and derivatives of the K\"ahler potential relating their area forms.

In \cite{CES}, Colbois and El Soufi introduced the conformal spectrum of a closed Riemannian manifold $(M,g)$, i.e. the sequence of conformal invariants
\begin{equation}\label{conf}
 \lambda_k^c(M,[g])=\sup_{\tilde g\in[g]}\bl_k(\tilde g),
 \qquad k\ge0.
\end{equation}
The finiteness of these quantities follows from Korevaar's eigenvalue bounds \cite{Kor}. Following the approach of Colbois and El Soufi, we consider the sequence of suprema of the individual eigenvalues in a fixed K\"ahler class and study how this sequence depends on the class.

Let $\Omega\in H^{1,1}(M,\mathbb R)$ be a K\"ahler class and let
\[
 \K_\Omega(M,J)=\{g\colon g\text{ is K\"ahler with respect to }J,
 \ [\omega_g]=\Omega\},
\]
where $\omega_g(X,Y)=g(JX,Y)$ is the K\"ahler form of $g$. All the metrics in $\K_\Omega(M,J)$ have the same volume:
\begin{equation}\label{vol}
 V_\Omega:=\frac{\langle\Omega^n,[M]\rangle}{n!}
 =\frac{1}{n!}\int_M\omega_g^n=|M|_g.
\end{equation}
Here $\Omega^n$ is the $n$-fold cup product of $\Omega$ and $[M]$ is the fundamental class of $M$ with its complex orientation. The brackets $\langle\cdot,\cdot\rangle$ denote the natural pairing between cohomology and homology given by evaluation of a cohomology class on a homology class.

\begin{definition}\label{def}
For every integer $k\ge0$ we set
\begin{equation}\label{Kspec}
 \lambda_k^K(M,J,\Omega):=
 \sup_{g\in\K_\Omega(M,J)}\lambda_k(g).
\end{equation}
The sequence $\{\lambda_k^K(M,J,\Omega)\}_{k\ge0}$ is called the \emph{K\"ahler spectrum} of $(M,J,\Omega)$. We also define its normalized version by
\begin{equation}\label{normK}
 \bl_k^K(M,J,\Omega):=
 \sup_{g\in\K_\Omega(M,J)}\bl_k(g)
 =V_\Omega^{1/n}\lambda_k^K(M,J,\Omega).
\end{equation}
\end{definition}

The use of the supremum rather than the maximum in \eqref{Kspec} is essential: the existence of a smooth maximizing metric is a separate variational problem.

Colbois and El Soufi \cite[Theorem~B]{CES} proved that the conformal spectrum of a closed Riemannian manifold of real dimension $d$ satisfies
\begin{equation}\label{CES-gap}
 (\lambda_{k+1}^c)^{{d}/{2}}-(\lambda_k^c)^{{d}/{2}}
 \ge d^{d/2}|\mathbb S^d|,\qquad k\ge0,
\end{equation}
where $\mathbb S^d$ is the unit round sphere. In particular, the conformal spectrum is strictly increasing. We show that there is no positive lower bound of this type for the normalized K\"ahler spectral gaps that is uniform over K\"ahler classes in complex dimension $n\ge2$, even when the underlying complex manifold and its volume are fixed.

Our first result concerns the K\"ahler spectrum of a product of a Riemann surface and a K\"ahler manifold. On a Riemann surface $(\Sigma,J_\Sigma)$, all Riemannian metrics $g$ compatible with $J_\Sigma$, i.e., satisfying $g(J_\Sigma X,J_\Sigma Y)=g(X,Y)$ for all tangent vectors $X,Y$, form a single conformal class $[J_\Sigma]$. Thus $[J_\Sigma]=[g]$ for any such metric $g$, and we write
\[
 \lambda_k^c(\Sigma):=\lambda_k^c(\Sigma,[J_\Sigma])
 =\lambda_k^c(\Sigma,[g]).
\]

\begin{theorem}\label{product}
Let $(\Sigma,J_\Sigma)$ be a closed connected Riemann surface and $(N,J_N)$ a closed connected K\"ahler manifold of complex dimension $n-1$, where $n\ge2$. Let $\Omega_\Sigma$ and $\Omega_N$ be K\"ahler classes on $\Sigma$ and $N$, respectively. Consider the product $(M,J)=(\Sigma\times N,J_\Sigma\times J_N)$ endowed with the K\"ahler class
\[
 \Omega=\pi_\Sigma^*\Omega_\Sigma+\pi_N^*\Omega_N,
\]
where $\pi_\Sigma$ and $\pi_N$ are the canonical projections. Set
\[
 A=\langle\Omega_\Sigma,[\Sigma]\rangle,\qquad
 W=\frac{\langle\Omega_N^{n-1},[N]\rangle}{(n-1)!}.
\]
Then, for every $k\ge1$,
\begin{equation}\label{product_bounds}
 \min\left\{\frac{\lambda_k^c(\Sigma)}{A},
 \lambda_1^K(N,J_N,\Omega_N)\right\}
 \le\lambda_k^K(M,J,\Omega)
 \le\frac{\lambda_k^c(\Sigma)}{A}.
\end{equation}
In particular, if
\begin{equation}\label{product_assumption}
 \lambda_1^K(N,J_N,\Omega_N)\ge\frac{\lambda_k^c(\Sigma)}{A},
\end{equation}
then
\begin{equation}\label{product_equality}
 \lambda_k^K(M,J,\Omega)=\frac{\lambda_k^c(\Sigma)}{A}.
\end{equation}
\end{theorem}

Combining Theorem~\ref{product} with \eqref{CES-gap} in real dimension two yields the following estimate for the K\"ahler spectral gaps.

\begin{corollary}\label{product_gap}
Under the hypotheses of Theorem~\ref{product}, let $0\le k<l$ and suppose that \eqref{product_assumption} holds with $l$ in place of $k$. Then
\begin{equation}\label{product_gap_eq}
 \lambda_l^K(M,J,\Omega)-\lambda_k^K(M,J,\Omega)
 \ge \frac{8\pi(l-k)}{A}.
\end{equation}
Equivalently, for the normalized K\"ahler eigenvalues one has
\[
 \bl_l^K(M,J,\Omega)-\bl_k^K(M,J,\Omega)
 \ge 8\pi(l-k)\frac{V_\Omega^{1/n}}{A}.
\]
In particular,
\[
 (\bl_{k+1}^K)^n-(\bl_k^K)^n
 \ge (8\pi)^n\frac{V_\Omega}{A^n}.
\]
\end{corollary}

In the case $\Sigma=\mathbb{CP}^1$, Theorem~\ref{product} provides explicit values of the K\"ahler eigenvalues.

\begin{corollary}\label{sphere_product}
In the notation of Theorem~\ref{product}, suppose that $\Sigma=\mathbb{CP}^1$ and
\[
 \lambda_1^K(N,J_N,\Omega_N)\ge\frac{8\pi k}{A}
\]
for some integer $k\ge1$. Then
\begin{equation}\label{sphere_product_eq}
 \lambda_j^K(\mathbb{CP}^1\times N,J,\Omega)
 =\frac{8\pi j}{A},\qquad 0\le j\le k.
\end{equation}
Moreover, for every $2\le j\le k$ the supremum defining this K\"ahler eigenvalue is not attained by a smooth K\"ahler metric.
\end{corollary}

By rescaling the class $\Omega_N$, the integer $k$ in Corollary~\ref{sphere_product} can be made arbitrarily large. Hence, on any product of this type, one can find classes for which an arbitrarily long initial segment of the K\"ahler spectrum is an arithmetic progression. This does not mean that the whole spectrum in one such class is an arithmetic progression.

We also obtain the following negative result concerning an analogue of \eqref{CES-gap} in higher complex dimensions.

\begin{theorem}\label{no_uniform_gap}
Let $(M,J)$ be $\mathbb{CP}^1\times\mathbb{CP}^{n-1}$ with its standard product complex structure, where $n\ge2$. Then, for every integer $k\ge0$,
\begin{equation}\label{no_uniform_gap_eq}
 \inf_{\substack{\Omega\ \text{K\"ahler class}\\ V_\Omega=1}}
 \left((\bl_{k+1}^K(M,J,\Omega))^n-
       (\bl_k^K(M,J,\Omega))^n\right)=0.
\end{equation}
\end{theorem}

Thus, even on a fixed projective manifold, a positive lower bound for these gaps, independent of the K\"ahler class, does not exist. Theorem~\ref{no_uniform_gap} does not exclude strict monotonicity of the K\"ahler spectrum in a given class.

Finally, using the variational formula of Apostolov, Jakobson and Kokarev \cite{AJK}, we obtain a restriction on the multiplicity of an eigenvalue at a smooth maximizing metric.

\begin{proposition}\label{attainment_gap}
Let $g\in\K_\Omega(M,J)$ attain $\lambda_k^K(M,J,\Omega)$ for some $k\ge1$. Suppose that
\[
 \lambda_{a-1}(g)<\lambda_a(g)=\cdots=\lambda_b(g)
 <\lambda_{b+1}(g),\qquad a\le k\le b.
\]
Then
\begin{equation}\label{attainment_gap_eq}
 \lambda_b^K(M,J,\Omega)>\lambda_k^K(M,J,\Omega).
\end{equation}
In particular, $k<b$. If the multiplicity of $\lambda_k(g)$ is two, then
\[
 \lambda_{k+1}^K(M,J,\Omega)>\lambda_k^K(M,J,\Omega).
\]
\end{proposition}

A second motivation for the study of the K\"ahler spectrum comes from Friedlander and Nadirashvili \cite{FN}, who introduced a differential invariant by minimizing the first conformal eigenvalue over all conformal classes. Higher order analogues were studied in the joint work of Karpukhin and the author \cite{KM}; see also \cite{Med} for the corresponding invariants of the conformal Steklov spectrum. Both works use limit formulae for degenerating conformal classes.

An analogous construction is also used in spin geometry, where the two extremal operations occur in reverse order. On a closed spin manifold of dimension $d\ge2$ with a fixed spin structure, the infimum of the first positive Dirac eigenvalue over unit-volume metrics in a conformal class is the B\"ar--Hijazi--Lott invariant \cite[Remark~1.1]{MartDirac}. The corresponding supremum is infinite \cite{AJDirac}. Replacing the first positive eigenvalue by the first \emph{nonnegative} one in the infimum and then taking the supremum over conformal classes gives the spinorial $\tau$-invariant \cite{AHTorus,AHSurgery,ADHSurgery}. Ammann and Humbert \cite[Theorem~1.3]{AHSurgery} showed that on closed connected spin surfaces this invariant depends only on the spin cobordism class. Its two possible values are zero and the value $2\sqrt{\pi}$ on the sphere, given by B\"ar's sharp inequality \cite{BarDirac}.

We investigate analogous questions for the K\"ahler spectrum. In doing so, we distinguish two ways of fixing the scale of a K\"ahler class: by its volume and by a linear functional on the K\"ahler cone. The former is the direct analogue of the conformal normalization, whereas the latter makes use of the cohomological nature of the K\"ahler variational problem. Denote the K\"ahler cone of $(M,J)$ by $\mathcal K(M,J)$ and its closure (the nef cone) by $\overline{\mathcal K(M,J)}$.

\begin{definition}\label{FNdef}
For $k\ge1$, we define the \emph{K\"ahler Friedlander--Nadirashvili invariant with volume normalization} by
\begin{equation}\label{FNK}
 I_k^K(M,J):=\inf_{\Omega\in\mathcal K(M,J)}
 \bl_k^K(M,J,\Omega)
 =\inf_{\substack{\Omega\in\mathcal K(M,J)\\ V_\Omega=1}}
 \lambda_k^K(M,J,\Omega).
\end{equation}
\end{definition}

The second equality in \eqref{FNK} follows from the scale invariance of $\bl_k^K(M,J,\Omega)$.

Unlike the conformal invariants on orientable surfaces, which equal $8\pi k$ by \cite[Theorem~1.4]{KM}, and the corresponding Steklov invariants, which equal $2\pi k$ by \cite[Theorem~1.5]{Med}, the invariants \eqref{FNK} need not be positive. Dropping the volume factor without imposing a different normalization would not remedy this phenomenon: by homogeneity, $\lambda_k^K(M,J,t\Omega)=t^{-1}\lambda_k^K(M,J,\Omega)$, so that $\inf_{\Omega\in\mathcal K(M,J)}\lambda_k^K(M,J,\Omega)=0$ on every K\"ahler manifold. On the other hand, even in the scale-invariant problem, the following condition ensures simultaneous vanishing.

\begin{theorem}\label{FNvanish}
Let $(M,J)$ admit a holomorphic map $\phi\colon M\to\mathbb{CP}^m$ of generic complex rank $r$, where $1\le r<n$. Set $\alpha=\phi^*[\omega_{\mathrm{FS}}]$ and let $\beta$ be any K\"ahler class on $M$. For $\varepsilon>0$ put $\Omega_\varepsilon=\alpha+\varepsilon\beta$. Then for every $k\ge1$ there exist positive constants $c,C_k$, independent of $\varepsilon\in(0,1]$, such that
\begin{equation}\label{collapse_rate}
 c\,\varepsilon^{(n-r)/n}\le
 \bl_k^K(M,J,\Omega_\varepsilon)
 \le C_k\,\varepsilon^{(n-r)/n}.
\end{equation}
In particular, $I_k^K(M,J)=0$ for every $k\ge1$, and the infimum in \eqref{FNK} is not attained by any K\"ahler class.
\end{theorem}

The hypothesis of Theorem~\ref{FNvanish} is satisfied whenever $M$ admits a surjective holomorphic map onto a projective variety of positive dimension less than $n$. In particular, it applies to products with a positive-dimensional projective factor and a positive-dimensional K\"ahler factor. The rate in \eqref{collapse_rate} reflects the rank of the map. Notice that along this particular family of classes the unnormalized K\"ahler spectrum remains bounded above and separated from zero for each fixed $k\ge1$. Indeed, as shown in the proof of the theorem, $V_{\Omega_\varepsilon}^{1/n}$ is of order $\varepsilon^{(n-r)/n}$. Thus the vanishing in \eqref{collapse_rate} is a consequence of the volume factor, rather than vanishing of the unnormalized eigenvalue supremum along this family.

In the case of a smooth holomorphic fibration over a curve, a more precise result holds. It gives an analogue of the limit formulae for degenerating conformal classes in \cite{KM,Med}.

\begin{theorem}\label{curve_limit}
Let $\pi\colon(M^n,J)\to(\Sigma,J_\Sigma)$ be a surjective holomorphic submersion onto a closed connected Riemann surface, with connected fibers, where $n\ge2$. Let $\Omega_\Sigma$ be a K\"ahler class on $\Sigma$ and $\beta$ a K\"ahler class on $M$. For $\varepsilon>0$ set
\[
 \Omega_\varepsilon=\pi^*\Omega_\Sigma+\varepsilon\beta,\qquad
 A=\langle\Omega_\Sigma,[\Sigma]\rangle,\qquad
 W=\frac{\langle(\beta|_F)^{n-1},[F]\rangle}{(n-1)!},
\]
where $F$ denotes any fiber of $\pi$. Then for every $k\ge1$,
\begin{equation}\label{curve_unnorm}
 \lim_{\varepsilon\to0^+}\lambda_k^K(M,J,\Omega_\varepsilon)
 =\frac{\lambda_k^c(\Sigma)}{A}.
\end{equation}
Equivalently, the normalized spectrum satisfies
\begin{equation}\label{curve_norm}
 \lim_{\varepsilon\to0^+}\varepsilon^{-(n-1)/n}
 \bl_k^K(M,J,\Omega_\varepsilon)
 =\frac{(AW)^{1/n}}{A}\lambda_k^c(\Sigma).
\end{equation}
\end{theorem}

In contrast to Theorem~\ref{FNvanish}, a sequence of unit-volume K\"ahler classes that is bounded in cohomology cannot make any of the normalized K\"ahler eigenvalues tend to zero.

\begin{theorem}\label{FNpositive}
Fix a K\"ahler class $\beta$ on $(M,J)$. There exists a constant $c=c(M,J,\beta)>0$ such that for every K\"ahler class $\Omega$ and every $k\ge1$,
\begin{equation}\label{mass_lower}
 \bl_k^K(M,J,\Omega)\ge
 c\,\frac{V_\Omega^{1/n}}{\langle\Omega\smile\beta^{n-1},[M]\rangle}.
\end{equation}
Consequently, if the unit-volume slice of the K\"ahler cone is bounded in $H^{1,1}(M,\mathbb R)$, then $I_k^K(M,J)>0$ for all $k\ge1$. This slice is bounded if and only if
\begin{equation}\label{nef_condition}
 \langle\alpha^n,[M]\rangle>0\quad\text{for every nonzero }
 \alpha\in\overline{\mathcal K(M,J)}.
\end{equation}
In particular, a necessary condition for $I_k^K(M,J)=0$ for any $k\ge1$ is the existence of a nonzero nef class $\alpha$ satisfying $\langle\alpha^n,[M]\rangle=0$.
\end{theorem}

For instance, condition \eqref{nef_condition} holds if $h^{1,1}(M)=1$. For unit-volume classes, \eqref{mass_lower} implies that if $\bl_k^K(M,J,\Omega_i)\to0$ for some fixed $k\ge1$, then $\|\Omega_i\|\to\infty$. Here $\|\cdot\|$ denotes any fixed norm on $H^{1,1}(M,\mathbb R)$. Example~\ref{aut_example} shows that the converse fails in general.

Proposition~\ref{split_decay} gives a partial converse to Theorem~\ref{FNpositive} for products of closed Riemann surfaces. For split unit-volume classes $\Omega$, that is, sums of pullbacks of K\"ahler classes from the factors, $\bl_k^K(M,J,\Omega)$ is bounded above and below by positive multiples of $\|\Omega\|^{-1}$ for each fixed $k\ge1$. Thus $\|\Omega_i\|\to\infty$ forces every fixed normalized K\"ahler eigenvalue to tend to zero along such a sequence.

Recall that a compact complex manifold $(M,J)$ is called \emph{Fano} if its first Chern class $c_1(M,J)$ is a K\"ahler class. On Fano manifolds the sufficient condition in Theorem~\ref{FNvanish} and the necessary condition in Theorem~\ref{FNpositive} for vanishing of the volume-normalized invariants are equivalent.

\begin{theorem}\label{fano_vanish}
On a Fano manifold $(M,J)$ of complex dimension $n$, the following conditions are equivalent.
\begin{enumerate}
\item[(i)] $I_k^K(M,J)=0$ for some $k\ge1$.
\item[(ii)] $I_k^K(M,J)=0$ for every $k\ge1$.
\item[(iii)] There is a nonzero nef class $\eta$ with $\langle\eta^n,[M]\rangle=0$.
\item[(iv)] There is a surjective holomorphic map from $M$ onto a projective variety $Y$ with $0<\dim_{\mathbb C}Y<n$.
\end{enumerate}
\end{theorem}

The preceding results suggest a different normalization of the K\"ahler spectrum. In contrast to volume, a mixed intersection with a fixed K\"ahler class is a linear function of the variable class. It remains positive on every nonzero nef class $\alpha$, even when $\langle\alpha^n,[M]\rangle=0$ (see the proof of Theorem~\ref{mixed_positive} below).

\begin{definition}\label{mixed_def}
Let $\beta$ be a fixed K\"ahler class on $(M,J)$. Set
\begin{equation}\label{mixed_mass}
 L_\beta(\Omega):=
 \frac{\langle\Omega\smile\beta^{n-1},[M]\rangle}
 {\langle\beta^n,[M]\rangle^{(n-1)/n}}.
\end{equation}
For every $k\ge1$ we define the \emph{mixed-intersection K\"ahler Friedlander--Nadirashvili invariant} by
\begin{equation}\label{mixed_FN}
 I_{k,\beta}^K(M,J):=\inf_{\Omega\in\mathcal K(M,J)}
 \lambda_k^K(M,J,\Omega)\,L_\beta(\Omega).
\end{equation}
\end{definition}

The following theorem shows that the mixed-intersection normalization avoids the vanishing phenomenon of Theorem~\ref{FNvanish}.

\begin{theorem}\label{mixed_positive}
Let $(M,J)$ be a closed connected K\"ahler manifold and let $\beta$ be any K\"ahler class on $M$. Then the invariants \eqref{mixed_FN} are finite and satisfy
\begin{equation}\label{mixed_order}
 0<I_{1,\beta}^K(M,J)\le I_{2,\beta}^K(M,J)\le\cdots.
\end{equation}
They are unchanged by rescaling $\beta$ and are invariant under biholomorphisms preserving the ray of $\beta$. Equivalently,
\begin{equation}\label{mixed_slice}
 I_{k,\beta}^K(M,J)=
 \inf_{\substack{\Omega\in\mathcal K(M,J)\\ L_\beta(\Omega)=1}}
 \lambda_k^K(M,J,\Omega),
\end{equation}
where the slice appearing on the right-hand side has compact closure in $H^{1,1}(M,\mathbb R)$ and its closure does not contain zero. Moreover, when $n=1$, one has $I_{k,\beta}^K(M,J)=I_k^K(M,J)=\lambda_k^c(M,[J])$. In arbitrary complex dimension the two normalizations are related by
\begin{equation}\label{mixed_relation}
 I_{k,\beta}^K(M,J)\ge (n!)^{1/n} I_k^K(M,J),\qquad
 \inf_{\beta\in\mathcal K(M,J)}I_{k,\beta}^K(M,J)
 =(n!)^{1/n} I_k^K(M,J).
\end{equation}
\end{theorem}

The factor $(n!)^{1/n}$ in \eqref{mixed_relation} is due to the convention \eqref{vol}. The second identity in \eqref{mixed_relation} shows that taking an additional infimum over the reference class recovers the original invariant up to this factor. Hence it is important to fix the reference ray in \eqref{mixed_FN}. In general, these invariants depend on both the complex structure and the choice of a distinguished K\"ahler ray.

On a Fano manifold the complex structure determines a canonical reference ray $\mathbb R_{>0}c_1(M,J)$ in \eqref{mixed_FN}. Similarly, if the canonical bundle $K_M$ is \emph{ample}, i.e., if $c_1(K_M)=-c_1(M,J)$ is a K\"ahler class, one can take $\beta=-c_1(M,J)$.

As a direct consequence of Theorem~\ref{curve_limit}, for any fixed reference class $\gamma\in\mathcal K(M,J)$ and for the family $\Omega_\varepsilon$ in that theorem, one has
\begin{equation}\label{mixed_curve}
 \lim_{\varepsilon\to0^+}\lambda_k^K(M,J,\Omega_\varepsilon)
 \,L_\gamma(\Omega_\varepsilon)
 =\frac{\lambda_k^c(\Sigma)}{A}\,L_\gamma(\pi^*\Omega_\Sigma)>0.
\end{equation}
In contrast to \eqref{curve_norm}, this formula requires no further rescaling by a power of $\varepsilon$. In particular, its right-hand side provides an upper bound for $I_{k,\gamma}^K(M,J)$.

On Hermitian symmetric spaces of compact type one can compute the first mixed-intersection invariant explicitly. The reference class can affect the infimum, but the maximizing ray is independent of this choice.

\begin{theorem}\label{symmetric_opt}
Let $M=\prod_{i=1}^r M_i$ be a product of irreducible Hermitian symmetric spaces of compact type with product complex structure $J$. Write $n_i=\dim_{\mathbb C} M_i$, $n=\sum_i n_i$, and let $\pi_i$ be the projections. For $\beta=\sum_i b_i\pi_i^*c_1(M_i)$ with $b_i>0$, we have
\begin{equation}\label{symmetric_inf}
 I_{1,\beta}^K(M,J)=\frac{4\pi}{n}
 \langle\beta^n,[M]\rangle^{1/n}\min_i\frac{n_i}{b_i}.
\end{equation}
For every such $\beta$, the functional $\Omega\mapsto \lambda_1^K(M,J,\Omega)\,L_\beta(\Omega)$ attains its maximum precisely on the K\"ahler--Einstein ray $\mathbb R_{>0}c_1(M)$. If $r>1$, its infimum is not attained.
\end{theorem}

For products of projective lines we also obtain estimates for all higher-order invariants. Denote by $J_{\mathrm{std}}$ the standard complex structure on $\mathbb{CP}^n$ and by $J_{\mathrm{prod}}$ the product of the standard complex structures on $(\mathbb{CP}^1)^n$.

\begin{corollary}\label{mixed_product_spheres}
Let $M=(\mathbb{CP}^1)^n$ with complex structure $J_{\mathrm{prod}}$, where $n\ge2$. Denote by $H_i$ the pullback of the positive generator of the second integral cohomology of the $i$-th factor. Let $\beta=\sum_{i=1}^n b_iH_i$ with $b_i>0$. Then
\begin{equation}\label{mixed_spheres_first}
 I_{1,\beta}^K(M,J_{\mathrm{prod}})=\frac{8\pi(n!)^{1/n}}{n}
 \frac{(b_1\cdots b_n)^{1/n}}{\max_{1\le i\le n}b_i}.
\end{equation}
For every $k\ge1$,
\begin{equation}\label{mixed_spheres_bounds}
 I_{1,\beta}^K(M,J_{\mathrm{prod}})\le I_{k,\beta}^K(M,J_{\mathrm{prod}})
 \le kI_{1,\beta}^K(M,J_{\mathrm{prod}}).
\end{equation}
Moreover, the infimum defining $I_{1,\beta}^K(M,J_{\mathrm{prod}})$ is not attained by any K\"ahler class.
\end{corollary}

Karpukhin and the author \cite[Theorem~1.4]{KM} proved that every closed orientable surface has the same conformal Friedlander--Nadirashvili invariants as the round sphere. Since $\mathbb{CP}^1$ is the Riemann sphere, a natural question is whether the mixed-intersection invariants in complex dimension $n$ always coincide with those of $\mathbb{CP}^n$. Corollary~\ref{mixed_product_spheres} yields counterexamples.

\begin{corollary}\label{mixed_not_universal}
For every $n\ge2$ and $k\ge1$, there exist reference K\"ahler classes $\beta$ on $(\mathbb{CP}^1)^n$ such that
\begin{equation}\label{mixed_not_universal_eq}
 I_{k,\beta}^K((\mathbb{CP}^1)^n,J_{\mathrm{prod}})
 <I_{k,[\omega_{\mathrm{FS}}]}^K(\mathbb{CP}^n,J_{\mathrm{std}}).
\end{equation}
In fact, for every such $n$ and $k$,
\[
 \inf_{\beta\in\mathcal K((\mathbb{CP}^1)^n,J_{\mathrm{prod}})}
 I_{k,\beta}^K((\mathbb{CP}^1)^n,J_{\mathrm{prod}})=0,
\]
although the invariant is strictly positive for each fixed $\beta$.
\end{corollary}

The freedom to choose the reference ray might seem to account for the failure of universality. On Fano manifolds we can fix the ray of $c_1(M)$ canonically. Even with this choice, the analogue of the smooth cobordism conjecture of Karpukhin and the author \cite[Conjecture~1.8]{KM} fails.

\begin{theorem}\label{mixed_cobordism}
For every $k\ge1$ there exist Fano manifolds $(M,J_M)$ and $(N,J_N)$ of the same complex dimension, both null-cobordant in oriented smooth cobordism, such that
\begin{equation}\label{mixed_cobordism_eq}
 I_{k,c_1(M)}^K(M,J_M)<I_{k,c_1(N)}^K(N,J_N).
\end{equation}
More precisely, one can take $M=(\mathbb{CP}^1)^n$ and $N=\mathbb{CP}^n$ with their standard complex structures, for any odd $n\ge3$ satisfying $n+1\ge2k$.
\end{theorem}

In particular, for each fixed $k$ the mixed-intersection invariant with the canonical Fano reference ray is not a smooth cobordism invariant on the class of Fano manifolds of arbitrary complex dimension. In Section~\ref{sec:FNconjectures} we prove these results and discuss the distinction from the surface case in \cite{KM}.

\subsection*{Organization of the paper}
Section~\ref{sec:basic} establishes finiteness and basic properties of the K\"ahler spectrum. In Section~\ref{sec:products} we compute an initial segment of the spectrum for certain product classes and rule out a uniform positive lower bound for the gaps in Theorem~\ref{no_uniform_gap}. Section~\ref{sec:local} deals with local deformations and smooth maximizers. In Section~\ref{sec:FN} we compare the two normalizations of the Friedlander--Nadirashvili invariants. Section~\ref{sec:fibration} gives the limiting spectrum for classes degenerating along holomorphic fibrations over curves. Section~\ref{sec:KE} proves Theorems~\ref{fano_vanish} and~\ref{symmetric_opt} and describes the limiting classes of minimizing sequences on Hermitian symmetric spaces. In Section~\ref{sec:FNconjectures} we use products of projective lines to disprove universality and smooth cobordism invariance for the mixed-intersection invariants. We conclude by taking infima and suprema over complex structures on a fixed oriented smooth manifold.

\subsection*{Acknowledgments}
The study was implemented in the framework of the Basic Research Program at HSE University (\mbox{HSE-BR-2025-84}).

\subsection*{AI usage statement}
The author carried out part of this work in 2019, well before the widespread adoption of generative AI. The main mathematical ideas and definitions in this paper are due to the author. The author used ChatGPT (OpenAI) to help draft proofs of several theorems in this paper. The author also used ChatGPT to edit the exposition and prepare the \LaTeX{} manuscript. The author has verified all calculations and proofs and takes full responsibility for the entire content of the paper.

\section{Finiteness and some properties}\label{sec:basic}

We recall the estimates used below. By Kokarev \cite[Theorem~1.2]{Kok}, if $\phi\colon M\to\mathbb{CP}^m$ is a nonconstant holomorphic map, then
\begin{equation}\label{Kok}
 \lambda_k^K(M,J,\Omega)\le C(n,m)
 \frac{\langle\phi^*[\omega_{\mathrm{FS}}]\smile\Omega^{n-1},[M]\rangle}
 {\langle\Omega^n,[M]\rangle}\,k,\qquad k\ge1,
\end{equation}
where $\omega_{\mathrm{FS}}$ is the Fubini--Study form normalized so that the diameter of the associated metric is $\pi/2$. Indeed, the bound in \cite{Kok} depends on the metric only through the cohomology class of its K\"ahler form. In particular, \eqref{Kok} proves finiteness for every projective manifold, as well as for certain nonprojective manifolds.

For an arbitrary closed K\"ahler manifold, finiteness follows from the recent preprint of Yuan \cite[Theorem~1]{Yuan}, according to which there exists a constant $C=C(M,J,\Omega)>0$ such that
\begin{equation}\label{Yuan}
 \lambda_k^K(M,J,\Omega)\le C(k+1),\qquad k\ge0.
\end{equation}
Moreover, in the projective case Yuan obtains the sharper estimate \cite[Corollary~3]{Yuan}
\begin{equation}\label{Yuanproj}
 \lambda_k^K(M,J,\Omega)\le C k^{1/n},\qquad k\ge1.
\end{equation}

\begin{proposition}\label{properties}
The K\"ahler spectrum has the following properties.
\begin{enumerate}
\item[(i)] $0=\lambda_0^K<\lambda_1^K\le\lambda_2^K\le\cdots$ and $\lambda_k^K\to+\infty$ as $k\to+\infty$.
\item[(ii)] For any $t>0$ one has $\lambda_k^K(M,J,t\Omega)=t^{-1}\lambda_k^K(M,J,\Omega)$. In particular, $\bl_k^K$ depends only on the ray generated by $\Omega$.
\item[(iii)] If $F\colon (M,J)\to(M',J')$ is a biholomorphism and $\Omega'$ is a K\"ahler class on $M'$, then
\[
 \lambda_k^K(M,J,F^*\Omega')=\lambda_k^K(M',J',\Omega').
\]
\item[(iv)] If $n=1$, then, for any $g\in\K_\Omega(M,J)$, $\bl_k^K(M,J,\Omega)=\lambda_k^c(M,[g])$.
\end{enumerate}
\end{proposition}

\begin{proof}
Assertion (i) follows from the ordering of the eigenvalues and the fact that $\lambda_k^K\ge\lambda_k(g)$ for any fixed $g\in\K_\Omega(M,J)$. Assertion (ii) follows from the identity $\lambda_k(tg)=t^{-1}\lambda_k(g)$ and the bijection $g\mapsto tg$ between $\K_\Omega(M,J)$ and $\K_{t\Omega}(M,J)$. Assertion (iii) follows by pulling back K\"ahler metrics via $F$. Finally, in complex dimension one, every metric Hermitian with respect to $J$ is K\"ahler, and all such metrics belong to the same conformal class. Since $H^2(M,\mathbb R)\simeq\mathbb R$, fixing their K\"ahler class is equivalent to fixing their area. Hence \eqref{normK} coincides with \eqref{conf} by rescaling.
\end{proof}

\begin{remark}
If $n\ge2$, two K\"ahler metrics with respect to $J$ that are conformal to one another differ by a constant factor. Indeed, if $\tilde\omega=e^{2u}\omega$ is closed, then $du\wedge\omega^{n-1}=0$, which implies $du=0$ by nondegeneracy of $\omega$. Thus the conformal and K\"ahler variational problems are genuinely different in higher dimensions.
\end{remark}

\begin{example}
Let $g_{\mathrm{FS}}$ be the Fubini--Study metric on $\mathbb{CP}^n$ of constant holomorphic sectional curvature $4$, and let $\Omega_{\mathrm{FS}}=[\omega_{\mathrm{FS}}]$. The bound of Bourguignon, Li and Yau \cite{BLY} is sharp in this class and gives
\[
 \lambda_1^K(\mathbb{CP}^n,J,\Omega_{\mathrm{FS}})
 =\lambda_1(g_{\mathrm{FS}})=4(n+1).
\]
\end{example}

\section{K\"ahler spectra of products}\label{sec:products}

\begin{proof}[Proof of Theorem~\ref{product}]
The volume of any metric $g\in\K_\Omega(M,J)$ is $V_\Omega=AW$. In what follows we use the convention $d^cf=-df\circ J$ on a complex manifold.

Let $g\in\K_\Omega(M,J)$ be arbitrary, and let $f\in C^\infty(\Sigma)$. Set $u=f\circ\pi_\Sigma$. It is easy to verify the following pointwise algebraic identity
\[
 du\wedge d^cu\wedge\omega_g^{n-1}
 =\frac{1}{n}|\nabla^g u|_g^2\,\omega_g^n.
\]
Since $dv_g=\omega_g^n/n!$ and $\pi_\Sigma$ is holomorphic, integration along the fibers gives
\begin{align*}
 \int_M|\nabla^g u|_g^2\,dv_g
 &=\frac{1}{(n-1)!}\int_M du\wedge d^cu\wedge\omega_g^{n-1}\\
 &=\int_\Sigma df\wedge d^cf
 \left(\frac{1}{(n-1)!}
  \int_{\pi_\Sigma^{-1}(x)}\omega_g^{n-1}\right).
\end{align*}
In the last line the expression in parentheses is understood as a function of $x\in\Sigma$. Since the restriction of $\Omega$ to each fiber is $\Omega_N$, this function is identically equal to $W$. Thus,
\begin{equation}\label{energy_product}
 \int_M|\nabla^g u|_g^2\,dv_g
 =W\int_\Sigma df\wedge d^cf.
\end{equation}

Let $h_g$ be the unique metric on $\Sigma$ compatible with $J_\Sigma$ whose volume form is
\begin{equation}\label{pushforward}
 dv_{h_g}=\frac{1}{W}(\pi_\Sigma)_*dv_g.
\end{equation}
Here $(\pi_\Sigma)_*$ denotes integration along the fibers. The right-hand side of \eqref{pushforward} is a smooth positive volume form on $\Sigma$. By construction,
\[
 |\Sigma|_{h_g}=\frac{|M|_g}{W}=A
\]
and
\begin{equation}\label{norm_product}
 \int_M u^2\,dv_g=W\int_\Sigma f^2\,dv_{h_g}.
\end{equation}

Since $h_g$ is compatible with $J_\Sigma$,
\[
 \int_\Sigma df\wedge d^cf
 =\int_\Sigma|\nabla^{h_g}f|_{h_g}^2\,dv_{h_g}.
\]
Combining this identity with \eqref{energy_product} and \eqref{norm_product}, we obtain
\begin{equation}\label{rayleigh_product}
 \frac{\displaystyle\int_M|\nabla^g u|_g^2\,dv_g}
 {\displaystyle\int_Mu^2\,dv_g}
 =
 \frac{\displaystyle\int_\Sigma|\nabla^{h_g}f|_{h_g}^2\,dv_{h_g}}
 {\displaystyle\int_\Sigma f^2\,dv_{h_g}}.
\end{equation}
In particular, the pullbacks of the first $k+1$ eigenfunctions of $\Delta_{h_g}$ span a $(k+1)$-dimensional subspace of $C^\infty(M)$ on which the Rayleigh quotient is bounded above by $\lambda_k(\Sigma,h_g)$. Hence the min--max principle implies
\[
 \lambda_k(M,g)\le\lambda_k(\Sigma,h_g)
 \le\frac{\lambda_k^c(\Sigma)}{A}.
\]
Taking the supremum over all $g\in\K_\Omega(M,J)$ proves the upper bound in \eqref{product_bounds}.

For the lower bound, take arbitrary metrics $h\in\K_{\Omega_\Sigma}(\Sigma,J_\Sigma)$ and $g_N\in\K_{\Omega_N}(N,J_N)$ and consider the product metric $h\oplus g_N\in\K_\Omega(M,J)$. Its eigenvalues, counted with multiplicity, are the numbers
\[
 \lambda_i(\Sigma,h)+\lambda_j(N,g_N),\qquad i,j\ge0.
\]
If $j\ge1$, the corresponding number is at least $\lambda_1(N,g_N)$. If $j=0$, at most $k$ of the eigenvalues are strictly smaller than $\lambda_k(\Sigma,h)$. Consequently,
\[
 \lambda_k(M,h\oplus g_N)
 \ge\min\{\lambda_k(\Sigma,h),\lambda_1(N,g_N)\}.
\]
Taking independent maximizing sequences on $\Sigma$ and $N$ and using Proposition~\ref{properties}(iv) gives the lower bound in \eqref{product_bounds}. Finally, \eqref{product_equality} follows immediately under assumption \eqref{product_assumption}.
\end{proof}

\begin{proof}[Proof of Corollary~\ref{product_gap}]
By the monotonicity of the conformal spectrum, the hypothesis ensures \eqref{product_assumption} for every index between $1$ and $l$. Thus Theorem~\ref{product} (and $\lambda_0^K=0$) yields
\[
 \lambda_l^K(M,J,\Omega)-\lambda_k^K(M,J,\Omega)
 =\frac{\lambda_l^c(\Sigma)-\lambda_k^c(\Sigma)}{A}.
\]
The right-hand side is at least $8\pi(l-k)/A$ by \eqref{CES-gap} with $d=2$. This proves \eqref{product_gap_eq}. The normalized inequalities follow from \eqref{normK} and $(x+y)^n-x^n\ge y^n$ for $x,y\ge0$.
\end{proof}

\begin{proof}[Proof of Corollary~\ref{sphere_product}]
By the uniformization theorem and the sharp eigenvalue inequalities of Karpukhin, Nadirashvili, Penskoi and Polterovich \cite{KNPP}, the conformal spectrum of $\mathbb{CP}^1$ is given by $\lambda_j^c(\mathbb{CP}^1)=8\pi j$ for every $j\ge1$. Hence \eqref{sphere_product_eq} follows from Theorem~\ref{product}. Moreover, for $j\ge2$ the sharp bound on the sphere is not attained by a smooth metric \cite{KNPP}. Since $h_g$ in \eqref{pushforward} is smooth for every $g\in\K_\Omega(M,J)$, the proof of Theorem~\ref{product} gives
\[
 \lambda_j(M,g)\le\lambda_j(\Sigma,h_g)<\frac{8\pi j}{A}.
\]
This proves the assertion concerning nonattainment.
\end{proof}

\begin{proof}[Proof of Theorem~\ref{no_uniform_gap}]
Let $\omega_1$ and $\omega_2$ be K\"ahler forms of unit volume on $\mathbb{CP}^1$ and $\mathbb{CP}^{n-1}$, respectively. Denote by $g_2$ the metric on $\mathbb{CP}^{n-1}$ corresponding to $\omega_2$. Let $\pi_1$ and $\pi_2$ denote the projections of $\mathbb{CP}^1\times\mathbb{CP}^{n-1}$ onto the first and second factors, respectively. For $t>0$ consider the product K\"ahler class
\[
 \Omega_t=t\pi_1^*[\omega_1]+
 t^{-1/(n-1)}\pi_2^*[\omega_2].
\]
The volume of this class is $t\cdot (t^{-1/(n-1)})^{n-1}=1$. The first factor has area $t$, whereas the first positive Laplace eigenvalue of the rescaled metric on the second factor is
\[
 \lambda_1(t^{-1/(n-1)}g_2)=
 t^{1/(n-1)}\lambda_1(g_2).
\]
For a fixed $k\ge0$ and all sufficiently large $t$ one has
\[
 t^{1/(n-1)}\lambda_1(g_2)\ge\frac{8\pi(k+1)}{t}.
\]
Thus Corollary~\ref{sphere_product} gives
\[
 \lambda_j^K(M,J,\Omega_t)=\frac{8\pi j}{t},
 \qquad 0\le j\le k+1.
\]
Since $V_{\Omega_t}=1$, we obtain
\[
 (\bl_{k+1}^K(M,J,\Omega_t))^n-
 (\bl_k^K(M,J,\Omega_t))^n
 =\frac{(8\pi)^n}{t^n}\big((k+1)^n-k^n\big)
 \longrightarrow0
\]
as $t\to+\infty$. The nonnegativity of the difference follows from Proposition~\ref{properties}(i). This proves \eqref{no_uniform_gap_eq}.
\end{proof}

\section{Local deformations and smooth maximizers}\label{sec:local}

One of the main ingredients of the proof of \eqref{CES-gap} in \cite{CES} is the insertion of a spherical bubble in a small coordinate ball. There is a simple obstruction to a direct adaptation of this construction to K\"ahler geometry.

\begin{lemma}\label{local_volume}
Let $B$ be a relatively compact coordinate ball in a complex manifold of complex dimension $n\ge2$. Suppose that $\omega$ and $\tilde\omega$ are K\"ahler forms defined on a neighborhood of $\overline B$ and that they coincide in a neighborhood of $\partial B$. Then
\[
 \int_B\tilde\omega^n=\int_B\omega^n.
\]
\end{lemma}

\begin{proof}
The difference $\tilde\omega-\omega$ is a compactly supported closed $2$-form on $B$. Since $H_c^2(B,\mathbb R)=0$ for $n\ge2$, there exists a compactly supported $1$-form $\alpha$ on $B$ such that $\tilde\omega-\omega=d\alpha$. Using the closedness of both K\"ahler forms, we find
\[
 \tilde\omega^n-\omega^n
 =d\left(\alpha\wedge
   \sum_{j=0}^{n-1}\tilde\omega^j\wedge\omega^{n-1-j}\right).
\]
The assertion now follows from Stokes' theorem.
\end{proof}

In particular, no sequence of K\"ahler deformations supported in coordinate balls shrinking to a point of a fixed smooth metric can give those balls a nonvanishing limiting volume.

\begin{proof}[Proof of Proposition~\ref{attainment_gap}]
Let $\lambda=\lambda_k(g)$ and $E_\lambda$ be the corresponding eigenspace. Given $\varphi\in C^\infty(M)$, consider the variation $\omega_t=\omega_g+tdd^c\varphi$, which is K\"ahler for sufficiently small $|t|$ and remains in $\Omega$. Denote by $g_t$ the corresponding metric. By the variational formula of \cite[Lemma~2.5 and formula~(2.4)]{AJK}, the derivatives of the analytic eigenvalue branches issuing from $\lambda$ are the eigenvalues, with respect to the $L^2(M,dv_g)$ inner product, of the symmetric form with quadratic expression
\[
 Q_\varphi(u)=\int_M\varphi
 \left(\lambda^2u^2-2\lambda|\nabla^g u|_g^2+
 |dd^cu|_g^2\right)\,dv_g,\qquad u\in E_\lambda.
\]
The formula is unchanged by adding a constant to $\varphi$; indeed, a constant potential induces the trivial variation.

Take $u\in E_\lambda\setminus\{0\}$ and let $p$ be a point where $|u|$ attains its maximum. Then $u(p)\ne0$ and $du(p)=0$. In particular, the expression multiplying $\varphi$ in the integrand of $Q_\varphi(u)$ is strictly positive at $p$. Choosing a nonzero nonnegative smooth function $\varphi$ supported in a sufficiently small neighborhood of $p$, we obtain $Q_\varphi(u)>0$. Thus the largest eigenvalue of $Q_\varphi$ is positive.

Since $b$ is the last index of the block of equal eigenvalues, the right derivative of $t\mapsto\lambda_b(g_t)$ at $0$ is the largest eigenvalue of $Q_\varphi$. It follows that $\lambda_b(g_t)>\lambda_b(g)$ for all sufficiently small positive $t$. Consequently,
\[
 \lambda_b^K(M,J,\Omega)\ge\lambda_b(g_t)
 >\lambda_b(g)=\lambda_k(g)=\lambda_k^K(M,J,\Omega),
\]
which proves \eqref{attainment_gap_eq}. If $b-a+1=2$, then $k<b$ implies $b=k+1$.
\end{proof}

\section{K\"ahler Friedlander--Nadirashvili invariants}\label{sec:FN}

\subsection{Volume normalization}
By Proposition~\ref{properties}, the quantities $I_k^K(M,J)$ are biholomorphic invariants. They are finite, nonnegative and nondecreasing in $k$. Moreover, when $n=1$, all K\"ahler classes belong to a single ray and Proposition~\ref{properties}(iv) gives
\[
 I_k^K(M,J)=\lambda_k^c(M,[J]).
\]
Taking a further infimum over complex structures on the underlying oriented surface recovers the classical invariants studied in \cite{KM}. This extra infimum is not part of Definition~\ref{FNdef}.

\begin{lemma}\label{masslemma}
Fix a K\"ahler class $\beta$ on $(M,J)$. There exists $c>0$ such that for every K\"ahler class $\Omega$,
\[
 \lambda_1^K(M,J,\Omega)\ge
 \frac{c}{\langle\Omega\smile\beta^{n-1},[M]\rangle}.
\]
\end{lemma}

\begin{proof}
Choose a reference K\"ahler form $\omega_0$ in $\beta$, rescaled if necessary so that $\int_M\omega_0^n=1$ (this only changes the constant in the desired estimate). First assume that $\langle\Omega\smile[\omega_0]^{n-1},[M]\rangle=1$. By Yau's solution of the Calabi conjecture \cite{Yau}, there is a K\"ahler form $\omega_\Omega$ in $\Omega$ such that
\[
 \omega_\Omega^n=\langle\Omega^n,[M]\rangle\,\omega_0^n.
\]
The normalized volume density relative to $\omega_0^n$ is thus identically one. For these metrics the $p$-Nash entropy in \cite{GPSS} vanishes, and the hypotheses of \cite[Theorem~1.1]{GPSS} are fulfilled with fixed $A=1$, any $p>n$, any fixed $K>0$ and $\gamma=1$. In particular, the Green function, normalized to have zero mean, satisfies
\[
 \sup_{x\in M}\int_M|G_{\omega_\Omega}(x,y)|\,
 \omega_\Omega^n(y)\le C,
\]
where the constant is independent of $\Omega$; no lower bound for $\langle\Omega^n,[M]\rangle$ is required. As observed in \cite[after Lemma~5.4]{GPSS}, applying the Green representation formula to a first nonconstant eigenfunction at a point of its maximum absolute value gives $\lambda_1(g_{\omega_\Omega})\ge c_0>0$ (up to the fixed convention for the Laplacian). Hence $\lambda_1^K(M,J,\Omega)\ge c_0$ under the above normalization. Rescaling an arbitrary class to satisfy the normalization and using Proposition~\ref{properties}(ii) proves the lemma.
\end{proof}

\begin{proof}[Proof of Theorem~\ref{FNpositive}]
Fix an arbitrary norm $\|\cdot\|$ on the finite-dimensional vector space $H^{1,1}(M,\mathbb R)$. By monotonicity and Lemma~\ref{masslemma},
\[
 \bl_k^K(M,J,\Omega)\ge V_\Omega^{1/n}\lambda_1^K(M,J,\Omega)
 \ge c\frac{V_\Omega^{1/n}}{\langle\Omega\smile\beta^{n-1},[M]\rangle}.
\]
In particular, the lower bound is uniform and positive on any bounded family of unit-volume K\"ahler classes. If the $k$-th normalized eigenvalue tends to zero along a unit-volume sequence, then $\langle\Omega_i\smile\beta^{n-1},[M]\rangle\to+\infty$ and consequently $\|\Omega_i\|\to+\infty$.

If the unit-volume slice is unbounded, take a sequence $\Omega_i$ in that slice with $\|\Omega_i\|\to\infty$. Passing to a subsequence, we obtain a nonzero nef class $\alpha$ with
\[
 \frac{\Omega_i}{\|\Omega_i\|}\longrightarrow\alpha,\qquad
 \langle\alpha^n,[M]\rangle=
 \lim_{i\to\infty}\frac{n!}{\|\Omega_i\|^n}=0.
\]
Conversely, suppose that there exists a nonzero nef class $\alpha$ such that $\langle\alpha^n,[M]\rangle=0$. By the convexity and openness of the K\"ahler cone, the class $\Omega_\varepsilon=\alpha+\varepsilon\beta$ is K\"ahler for every $\varepsilon>0$. Since
\[
 V_{\Omega_\varepsilon}\longrightarrow 0,\qquad
 \|\Omega_\varepsilon\|\longrightarrow\|\alpha\|>0
\]
as $\varepsilon\to0^+$, the normalized classes
\[
 \widehat\Omega_\varepsilon
 =\frac{\Omega_\varepsilon}{V_{\Omega_\varepsilon}^{1/n}}
\]
satisfy
\[
 V_{\widehat\Omega_\varepsilon}=1,\qquad
 \|\widehat\Omega_\varepsilon\|
 =\frac{\|\Omega_\varepsilon\|}{V_{\Omega_\varepsilon}^{1/n}}
 \longrightarrow+\infty.
\]
Hence the unit-volume slice of the K\"ahler cone is unbounded. This proves the equivalence and completes the proof.
\end{proof}

\begin{corollary}\label{h11}
If $h^{1,1}(M)=1$, then $I_k^K(M,J)=\bl_k^K(M,J,\Omega)>0$ for any K\"ahler class $\Omega$ and $k\ge1$. In particular,
\[
 I_1^K(\mathbb{CP}^n,J_{\mathrm{std}})
 =\frac{4\pi(n+1)}{(n!)^{1/n}}.
\]
\end{corollary}

\begin{proof}
Since $h^{1,1}(M)=1$, we have $\mathcal K(M,J)=\{t\Omega\mid t>0\}$ for any K\"ahler class $\Omega$. Hence, by \eqref{FNK} and Proposition~\ref{properties}(ii),
\[
 I_k^K(M,J)=\inf_{t>0}\bl_k^K(M,J,t\Omega)
 =\bl_k^K(M,J,\Omega).
\]
Positivity follows from Proposition~\ref{properties}(i).

For $\mathbb{CP}^n$ with the Fubini--Study metric of holomorphic sectional curvature $4$, the volume is $\pi^n/n!$ and the supremum of the first eigenvalue in its class is $4(n+1)$ by \cite{BLY}.
\end{proof}

\begin{proof}[Proof of Theorem~\ref{FNvanish}]
Put $\eta=\phi^*\omega_{\mathrm{FS}}$, so that $[\eta]=\alpha$, and let $\omega_\beta$ be a K\"ahler representative of $\beta$. Since $\phi$ is holomorphic of generic complex rank $r$, the form $\eta$ is semipositive and has complex rank at most $r$ everywhere and exactly $r$ on a nonempty open subset of $M$. Consequently, $\eta^{r+1}=0$, while $\eta^r\wedge\omega_\beta^{n-r}$ is nonnegative everywhere and strictly positive on that subset. Hence
\[
 \alpha^{r+1}=0,\qquad
 D:=\langle\alpha^r\smile\beta^{n-r},[M]\rangle
 =\int_M\eta^r\wedge\omega_\beta^{n-r}>0.
\]
The binomial expansion gives
\begin{align*}
 \langle\Omega_\varepsilon^n,[M]\rangle
 &=\binom nr D\,\varepsilon^{n-r}+O(\varepsilon^{n-r+1}),\\
 \langle\alpha\smile\Omega_\varepsilon^{n-1},[M]\rangle
 &=\binom{n-1}{r-1}D\,\varepsilon^{n-r}
    +O(\varepsilon^{n-r+1}).
\end{align*}
In particular,
\[
 \frac{\langle\alpha\smile\Omega_\varepsilon^{n-1},[M]\rangle}
 {\langle\Omega_\varepsilon^n,[M]\rangle}
 \longrightarrow\frac rn.
\]
Now Kokarev's estimate \eqref{Kok} implies that $\lambda_k^K(M,J,\Omega_\varepsilon)$ is bounded from above by a constant times $k$, independently of $\varepsilon\in(0,1]$. Since $V_{\Omega_\varepsilon}^{1/n}$ is of order $\varepsilon^{(n-r)/n}$, this proves the upper bound in \eqref{collapse_rate}. The lower bound follows from \eqref{mass_lower} and the uniform upper bound for $\langle\Omega_\varepsilon\smile\beta^{n-1},[M]\rangle$. Thus $I_k^K(M,J)=0$. Nonattainment follows from the strict positivity of $\lambda_k(g)$ for each fixed K\"ahler metric and $k\ge1$.
\end{proof}

For arbitrary sequences of unit-volume K\"ahler classes, Kokarev's estimate gives the following sufficient condition for each normalized K\"ahler eigenvalue to tend to zero.

\begin{proposition}\label{sequence_vanish}
Let $\phi\colon M\to\mathbb{CP}^m$ be a nonconstant holomorphic map and put $\alpha=\phi^*[\omega_{\mathrm{FS}}]$. If $\{\Omega_i\}$ is a sequence of unit-volume K\"ahler classes such that
\[
 \langle\alpha\smile\Omega_i^{n-1},[M]\rangle\longrightarrow0,
\]
then $\bl_k^K(M,J,\Omega_i)\to0$ for every fixed $k\ge1$.
\end{proposition}

\begin{proof}
By \eqref{Kok},
\[
 0\le\bl_k^K(M,J,\Omega_i)\le
 \frac{C(n,m)k}{n!}\langle\alpha\smile\Omega_i^{n-1},[M]\rangle.
\]
The conclusion follows immediately.
\end{proof}

\begin{example}\label{aut_example}
Let $E=\mathbb C/\Lambda$ be an elliptic curve with a translation-invariant K\"ahler form $\omega_E$ of area one. On $M=E\times E$ with projections $\pi_1,\pi_2$, set $\omega_0=\pi_1^*\omega_E+\pi_2^*\omega_E$. Then $\frac12\int_M\omega_0^2=(\int_E\omega_E)^2=1$. The matrix $T=\left(\begin{smallmatrix}2&1\\1&1\end{smallmatrix}\right) \in\mathrm{SL}(2,\mathbb Z)$ induces the biholomorphism $F(z,w)=(2z+w,z+w)$ of $M$. Hence each class $\Omega_i=(F^i)^*[\omega_0]$, $i\geq0$, has unit volume.

Consider the curve $C=E\times\{0\}$ with inclusion $\iota(z)=(z,0)$. If $(a_i,c_i)^t$ is the first column of $T^i$, then $(F^i\circ\iota)(z)=(a_i z,c_i z)$. Since multiplication by $m\in\mathbb Z$ on $E$ pulls $\omega_E$ back to $m^2\omega_E$, we have
\[
 \langle\Omega_i,[C]\rangle
 =\int_E(F^i\circ\iota)^*\omega_0
 =(a_i^2+c_i^2)\int_E\omega_E=a_i^2+c_i^2.
\]
Since $a_0=1$, $c_i\geq0$ and $a_{i+1}=2a_i+c_i$, we have $a_i\geq2^i$. Thus the area of $C$ tends to infinity, so $\|\Omega_i\|\to+\infty$ by continuity of the pairing with $[C]$. Yet the classes are biholomorphically equivalent, and Proposition~\ref{properties}(iii) gives
\[
 \bl_k^K(M,J,\Omega_i)=\bl_k^K(M,J,\Omega_0)>0
 \qquad (i\geq0,\ k\geq1),
\]
even though $I_k^K(M,J)=0$ by Theorem~\ref{FNvanish}.
\end{example}

By the proof of Theorem~\ref{FNpositive}, if $\bl_k^K(M,J,\Omega_i)\to0$ for some fixed $k\geq1$ along a sequence of unit-volume classes, then $\|\Omega_i\|\to+\infty$. Example~\ref{aut_example} shows that the converse fails even when $I_k^K(M,J)=0$.

\subsection{Mixed-intersection normalization}
We first record that $L_\beta$ is strictly positive on the nonzero nef classes. Indeed, fix a K\"ahler form $\omega_\beta$ representing $\beta$ and a norm on $H^{1,1}(M,\mathbb R)$. By Poincar\'e duality, this norm is bounded by a constant times the sum of the absolute values of pairings with finitely many fixed smooth closed $(2n-2)$-forms. If $\omega$ is a K\"ahler form and $\eta$ is one of these forms, positivity of $\omega$ and compactness of $M$ give
\[
 \left|\int_M\omega\wedge\eta\right|
 \le C_\eta\int_M\omega\wedge\omega_\beta^{n-1}.
\]
For instance, this follows pointwise by diagonalizing $\omega$ with respect to $\omega_\beta$ and bounding the coefficients of the $(n-1,n-1)$ component of $\eta$. Thus, with a constant depending on $\beta$ and the chosen norm,
\begin{equation}\label{mass_controls_norm}
 \|\Omega\|\le C L_\beta(\Omega),
 \qquad \Omega\in\overline{\mathcal K(M,J)}.
\end{equation}
Here the extension from K\"ahler to nef classes follows by continuity. In particular, the linear functional $L_\beta$ is strictly positive on the nonzero nef classes.

\begin{proof}[Proof of Theorem~\ref{mixed_positive}]
The product $\lambda_k^K(M,J,\Omega)\,L_\beta(\Omega)$ in \eqref{mixed_FN} depends only on the ray of $\Omega$ by Proposition~\ref{properties}(ii) and the linearity of $L_\beta$. Rescaling $\Omega$ by $L_\beta(\Omega)^{-1}$ gives \eqref{mixed_slice}. Formula \eqref{mixed_mass} is unchanged by rescaling $\beta$. If $F\colon (M,J)\to(M',J')$ is a biholomorphism and $\beta'$ a reference K\"ahler class on $M'$, then
\[
 L_{F^*\beta'}(F^*\Omega')=L_{\beta'}(\Omega').
\]
Together with Proposition~\ref{properties}(iii), this yields $I_{k,F^*\beta'}^K(M,J)=I_{k,\beta'}^K(M',J')$, proving the claimed invariance. The closure of the slice in \eqref{mixed_slice} is bounded by \eqref{mass_controls_norm} and lies in the affine hyperplane $L_\beta=1$, so it is compact and does not contain zero. It is precisely the intersection of this hyperplane with the nef cone: for a nef class in that intersection, approximate it by $\Omega+\varepsilon\beta$ and rescale to lie in the slice.

Positivity follows from Lemma~\ref{masslemma}. More precisely, for all $k\ge1$ and all K\"ahler classes $\Omega$ we have
\[
 \lambda_k^K(M,J,\Omega)\,L_\beta(\Omega)
 \ge \frac{c(M,J,\beta)}{\langle\beta^n,[M]\rangle^{(n-1)/n}}>0.
\]
Taking the infimum proves the strict lower bound in \eqref{mixed_order}. Finiteness follows by evaluating the product at $\Omega=\beta$, and monotonicity follows by taking infima in the pointwise ordering of the K\"ahler eigenvalues. In complex dimension one, $L_\beta(\Omega)=V_\Omega$, and the equality with the conformal spectrum follows from Proposition~\ref{properties}(iv).

It remains to compare the two normalizations. By Yau's theorem \cite{Yau}, for any K\"ahler class $\Omega$ there is a representative $\omega$ such that
\[
 \omega^n=\frac{\langle\Omega^n,[M]\rangle}
 {\langle\beta^n,[M]\rangle}\,\omega_\beta^n.
\]
The arithmetic-geometric mean inequality for the eigenvalues of $\omega$ with respect to $\omega_\beta$ gives pointwise
\[
 \omega\wedge\omega_\beta^{n-1}\ge
 \left(\frac{\langle\Omega^n,[M]\rangle}
 {\langle\beta^n,[M]\rangle}\right)^{1/n}\omega_\beta^n.
\]
After integration and division by $\langle\beta^n,[M]\rangle^{(n-1)/n}$, we obtain
\begin{equation}\label{mixed_volume}
 L_\beta(\Omega)\ge\langle\Omega^n,[M]\rangle^{1/n}
 =(n!)^{1/n}V_\Omega^{1/n}.
\end{equation}
Multiplication by $\lambda_k^K(M,J,\Omega)$ and passage to the infimum over $\Omega$ give the first inequality in \eqref{mixed_relation}. For the reverse inequality after taking an infimum over reference classes, use $\beta=\Omega$:
\[
 \inf_{\beta\in\mathcal K(M,J)} I_{k,\beta}^K(M,J)
 \le I_{k,\Omega}^K(M,J)
 \le \lambda_k^K(M,J,\Omega)\,L_\Omega(\Omega)
 =(n!)^{1/n}\bl_k^K(M,J,\Omega).
\]
As $\Omega$ is arbitrary, this proves \eqref{mixed_relation}.
\end{proof}

\begin{remark}\label{mixed_one_ray}
When $h^{1,1}(M)=1$, the K\"ahler cone is a single ray and equality holds in \eqref{mixed_volume} for every pair of K\"ahler classes. Consequently, $I_{k,\beta}^K(M,J)=(n!)^{1/n}I_k^K(M,J)$. In particular, for the standard complex structure on $\mathbb{CP}^n$, Corollary~\ref{h11} yields $I_{1,\beta}^K=4\pi(n+1)$.
\end{remark}

\section{Degeneration along holomorphic fibrations over curves}\label{sec:fibration}

The pullback argument in the proof of Theorem~\ref{product} has the following extension to smooth holomorphic fibrations.

\begin{lemma}\label{curve_upper}
Let $\pi\colon M\to\Sigma$ be as in Theorem~\ref{curve_limit}. For an arbitrary K\"ahler class $\Omega$ on $M$, put $W_\Omega=\langle(\Omega|_F)^{n-1},[F]\rangle/(n-1)!$. Then
\begin{equation}\label{fiberupper}
 \lambda_k^K(M,J,\Omega)\le
 \frac{W_\Omega}{V_\Omega}\lambda_k^c(\Sigma),\qquad k\ge1.
\end{equation}
\end{lemma}

\begin{proof}
All fibers are homologous since $\pi$ is a proper submersion onto a connected base. For any $g\in\K_\Omega(M,J)$ and $f\in C^\infty(\Sigma)$ the K\"ahler identity and fiber integration as in \eqref{energy_product} give
\[
 \int_M|\nabla^g(f\circ\pi)|_g^2\,dv_g
 =W_\Omega\int_\Sigma df\wedge d^cf.
\]
The metric $h_g$ on $\Sigma$ compatible with $J_\Sigma$ and with volume form $W_\Omega^{-1}\pi_*dv_g$ has area $V_\Omega/W_\Omega$. Thus the Rayleigh quotients of $f\circ\pi$ and $f$ for $g$ and $h_g$, respectively, are equal. The min--max principle proves \eqref{fiberupper} after taking the supremum over $g$.
\end{proof}

\begin{lemma}\label{adiabatic}
Under the hypotheses of Theorem~\ref{curve_limit}, let $h$ be any K\"ahler metric on $\Sigma$ and let $g_\beta$ be any K\"ahler metric in $\beta$. For $\varepsilon>0$ let $g_\varepsilon$ be the K\"ahler metric corresponding to the form $\pi^*\omega_h+\varepsilon\omega_{g_\beta}$. Then for every $k\ge0$,
\begin{equation}\label{adiabatic_eq}
 \lim_{\varepsilon\to0^+}\lambda_k(g_\varepsilon)=\lambda_k(h).
\end{equation}
\end{lemma}

\begin{proof}
Use the $g_\beta$-orthogonal, $J$-invariant splitting $TM=\mathcal H\oplus\mathcal V$, where $\mathcal V=\ker d\pi$. With respect to this splitting the metric is block diagonal, with horizontal part $\pi^*h+\varepsilon g_\beta|_{\mathcal H}$ and vertical part $\varepsilon g_\beta|_{\mathcal V}$. Since $(\pi^*\omega_h)^2=0$, expanding $\omega_{g_\varepsilon}^n/n!$ gives
\[
 d\mu_\varepsilon:=\varepsilon^{-(n-1)}dv_{g_\varepsilon}
 =d\mu_0+\varepsilon\,dv_{g_\beta},\qquad
 d\mu_0=\frac{\pi^*\omega_h\wedge\omega_{g_\beta}^{n-1}}{(n-1)!}.
\]
Thus $d\mu_\varepsilon$ converges to the positive volume form $d\mu_0$ in the $C^\infty$ topology on the space $\Omega^{2n}(M)$ of top-degree differential forms. This means that in every coordinate chart the coefficients of the forms and all their partial derivatives converge uniformly on compact subsets of the chart. By the projection formula for integration along the fibers and the definition of $W$ in Theorem~\ref{curve_limit}, we have
\[
 \pi_*d\mu_0
 =\omega_h\wedge\pi_*\left(\frac{\omega_{g_\beta}^{n-1}}{(n-1)!}\right)
 =W\omega_h=W\,dv_h.
\]
For $f\in C^\infty(\Sigma)$ set $u=f\circ\pi$. It follows that
\[
 \int_M u^2\,d\mu_\varepsilon
 =\int_\Sigma f^2\,\pi_*d\mu_0+\varepsilon\int_M u^2\,dv_{g_\beta}
 =W\int_\Sigma f^2\,dv_h+\varepsilon\int_M u^2\,dv_{g_\beta}.
\]
On each fiber $F$ we have $\omega_{g_\varepsilon}|_F=\varepsilon\omega_{g_\beta}|_F$, so that $W_{[\omega_{g_\varepsilon}]}=\varepsilon^{n-1}W$. Thus the computation in the proof of Lemma~\ref{curve_upper} gives
\[
 \int_M|\nabla^{g_\varepsilon}u|_{g_\varepsilon}^2\,d\mu_\varepsilon
 =\varepsilon^{-(n-1)}W_{[\omega_{g_\varepsilon}]}
 \int_\Sigma df\wedge d^cf
 =W\int_\Sigma|\nabla^h f|_h^2\,dv_h.
\]
Since the normalization of the volume form cancels in the Rayleigh quotient, for every $f\ne0$ we obtain
\[
 R_{g_\varepsilon}(f\circ\pi)
 =\frac{W\int_\Sigma|\nabla^h f|_h^2\,dv_h}
 {W\int_\Sigma f^2\,dv_h+\varepsilon\int_M(f\circ\pi)^2\,dv_{g_\beta}}
 \le R_h(f).
\]
Let $E_k$ be the span of the first $k+1$ orthonormal eigenfunctions of $\Delta_h$, including the constant eigenfunction. Since $\pi$ is surjective, $\dim\pi^*E_k=k+1$. The min--max principle yields
\[
 \lambda_k(g_\varepsilon)
 \le\max_{0\ne f\in E_k}R_{g_\varepsilon}(f\circ\pi)
 \le\max_{0\ne f\in E_k}R_h(f)=\lambda_k(h)
\]
for every $\varepsilon>0$. In particular, $\limsup_{\varepsilon\to0^+}\lambda_k(g_\varepsilon)\le\lambda_k(h)$.

For the lower bound, choose a sequence $\varepsilon_i\to0^+$ along which the lower limit is realized. Choose the first $k+1$ eigenfunctions $u_{i,0},\ldots,u_{i,k}$ on $M$, orthonormal in $L^2(M,d\mu_{\varepsilon_i})$. Write $d_{\mathcal H}u$ and $d_{\mathcal V}u$ for the restrictions of $du$ to the horizontal and vertical distributions. We may assume that $\varepsilon_i\le1$. Since any two smooth bundle metrics on a vector bundle over a compact manifold are uniformly equivalent, there exists a constant $C_0\ge1$ such that
\[
 b_\varepsilon:=(\pi^*h+\varepsilon g_\beta)|_{\mathcal H}
 \le C_0\,g_\beta|_{\mathcal H},\qquad 0<\varepsilon\le1.
\]
Thus for every $x\in M$ and every covector $\xi\in\mathcal H_x^*$,
\[
 |\xi|_{b_\varepsilon}^2
 =\sup_{0\ne v\in\mathcal H_x}
 \frac{|\xi(v)|^2}{b_\varepsilon(v,v)}
 \ge C_0^{-1}\sup_{0\ne v\in\mathcal H_x}
 \frac{|\xi(v)|^2}{g_\beta(v,v)}
 =C_0^{-1}|\xi|_{g_\beta}^2.
\]
Applying this inequality to $d_{\mathcal H}u$ and using the fact that the vertical block of $g_\varepsilon$ is $\varepsilon g_\beta|_{\mathcal V}$, we obtain
\[
 |du|_{g_\varepsilon}^2
 =|d_{\mathcal H}u|_{b_\varepsilon}^2
  +\varepsilon^{-1}|d_{\mathcal V}u|_{g_\beta}^2
 \ge C_0^{-1}|d_{\mathcal H}u|_{g_\beta}^2
  +\varepsilon^{-1}|d_{\mathcal V}u|_{g_\beta}^2.
\]
Using $d\mu_0\le d\mu_{\varepsilon_i}$ and the normalization of the eigenfunctions, we deduce that for $0\le j\le k$,
\begin{align*}
 &\int_M\left(|d_{\mathcal H}u_{i,j}|_{g_\beta}^2+
 \varepsilon_i^{-1}|d_{\mathcal V}u_{i,j}|_{g_\beta}^2\right)d\mu_0\\
 &\qquad\le C_0\int_M|du_{i,j}|_{g_{\varepsilon_i}}^2\,d\mu_{\varepsilon_i}
 = C_0\lambda_j(g_{\varepsilon_i})\le C_0\lambda_k(h).
\end{align*}
Since $d\mu_0$ and $dv_{g_\beta}$ are uniformly equivalent and $\int_M u_{i,j}^2\,d\mu_0\le1$, the functions $u_{i,j}$ are bounded in $H^1(M,g_\beta)$ and $\|d_{\mathcal V}u_{i,j}\|_{L^2(M,g_\beta)}^2\le C\varepsilon_i\to0$. By weak compactness in $H^1(M,g_\beta)$ and the Rellich--Kondrachov compactness theorem, we may pass to a common subsequence such that $u_{i,j}\rightharpoonup u_j$ in $H^1(M,g_\beta)$ and $u_{i,j}\to u_j$ in $L^2(M,g_\beta)$ for every $0\le j\le k$.

The vertical weak derivative of each $u_j$ vanishes. By Ehresmann's theorem, $\pi$ is a locally trivial smooth fiber bundle. In a local trivialization $\pi^{-1}(U)\simeq U\times F$, Fubini's theorem and the Poincar\'e inequality on the connected fiber $F$ imply that $u_j(x,\cdot)$ is constant almost everywhere on $F$ for almost every $x\in U$. Thus
\[
 u_j(x,y)=f_{j,U}(x)\quad\text{a.e.},\qquad
 f_{j,U}(x):=\frac{1}{\operatorname{Vol}(F)}
 \int_F u_j(x,y)\,dv_F(y),
\]
where $dv_F$ is the volume form of a fixed Riemannian metric on $F$. Since averaging over $F$ commutes with weak differentiation in the base variables, $f_{j,U}\in H^1_{\mathrm{loc}}(U)$. These local functions agree almost everywhere on overlaps and hence define a global function $f_j\in H^1(\Sigma,h)$ such that $u_j=f_j\circ\pi$ almost everywhere on $M$.

Since $d\mu_{\varepsilon_i}/d\mu_0$ converges uniformly to one, orthonormality passes to the limit:
\[
 W\int_\Sigma f_j f_l\,dv_h=\delta_{jl},\qquad 0\le j,l\le k.
\]

Let $a_0,\ldots,a_k\in\mathbb R$, put $f=\sum_{j=0}^k a_j f_j$ and $u_i=\sum_{j=0}^k a_j u_{i,j}$. The inverse horizontal block of $g_{\varepsilon_i}$ converges uniformly to that of $\pi^*h$ on $\mathcal H$. Weak lower semicontinuity of the horizontal energy and nonnegativity of the vertical energy give
\begin{align*}
 W\int_\Sigma|\nabla^h f|_h^2\,dv_h
 &\le\liminf_{i\to\infty}\int_M|\nabla^{g_{\varepsilon_i}}u_i|
 _{g_{\varepsilon_i}}^2\,d\mu_{\varepsilon_i}\\
 &\le\left(\lim_{i\to\infty}\lambda_k(g_{\varepsilon_i})\right)
 \sum_{j=0}^k a_j^2.
\end{align*}
As $\sum_{j=0}^k a_j^2=W\int_\Sigma f^2\,dv_h$, the span of the $f_j$ is a $(k+1)$-dimensional subspace of $H^1(\Sigma,h)$ on which the Rayleigh quotient does not exceed the lower limit of $\lambda_k(g_\varepsilon)$. The min--max principle gives the reverse inequality and proves \eqref{adiabatic_eq}.
\end{proof}

\begin{proof}[Proof of Theorem~\ref{curve_limit}]
Since $(\pi^*\Omega_\Sigma)^2=0$, direct expansion yields
\[
 V_{\Omega_\varepsilon}=\varepsilon^{n-1}AW+\varepsilon^n V_\beta,
 \qquad W_{\Omega_\varepsilon}=\varepsilon^{n-1}W.
\]
By Lemma~\ref{curve_upper},
\[
 \lambda_k^K(M,J,\Omega_\varepsilon)\le
 \frac{\lambda_k^c(\Sigma)}{A+\varepsilon V_\beta/W}.
\]
This provides the requisite upper limit. For any $h$ in the class $\Omega_\Sigma$, the metrics of Lemma~\ref{adiabatic} belong to $\Omega_\varepsilon$. Thus
\[
 \liminf_{\varepsilon\to0^+}\lambda_k^K(M,J,\Omega_\varepsilon)
 \ge\lim_{\varepsilon\to0^+}\lambda_k(g_\varepsilon)=\lambda_k(h).
\]
Taking the supremum over such $h$ proves \eqref{curve_unnorm}. Finally, multiplying by $\varepsilon^{-(n-1)/n}V_{\Omega_\varepsilon}^{1/n}$, which tends to $(AW)^{1/n}$, gives \eqref{curve_norm}. The mixed-intersection limit \eqref{mixed_curve} follows directly from \eqref{curve_unnorm}, since $L_\gamma$ is linear and continuous and $\pi^*\Omega_\Sigma$ is a nonzero nef class. Its positivity follows from \eqref{mass_controls_norm}.
\end{proof}

\begin{corollary}\label{curve_sequence}
Let $\pi\colon M\to\Sigma$ be as in Theorem~\ref{curve_limit} and let $\{\Omega_i\}$ be any sequence of unit-volume K\"ahler classes. If $W_{\Omega_i}\to0$, then $\bl_k^K(M,J,\Omega_i)\to0$ for every fixed $k\ge1$.
\end{corollary}

\begin{proof}
Since $V_{\Omega_i}=1$, \eqref{fiberupper} gives $\bl_k^K(M,J,\Omega_i)\le W_{\Omega_i}\lambda_k^c(\Sigma)$.
\end{proof}

\begin{proposition}\label{split_decay}
Let $M=\prod_{j=1}^n\Sigma_j$, $n\ge2$, be a product of closed connected Riemann surfaces with the product complex structure $J$. Fix a norm on $H^{1,1}(M,\mathbb R)$. There exist $c>0$ and, for each $k\ge1$, a constant $C_k>0$ such that every split K\"ahler class $\Omega$ of unit volume satisfies
\[
 \frac{c}{\|\Omega\|}\le \bl_k^K(M,J,\Omega)
 \le\frac{C_k}{\|\Omega\|}.
\]
In particular, for any sequence of split unit-volume classes $\Omega_i$, the following conditions are equivalent.
\begin{enumerate}
\item[(i)] $\|\Omega_i\|\to\infty$.
\item[(ii)] $\bl_k^K(M,J,\Omega_i)\to0$ for some fixed $k\ge1$.
\item[(iii)] $\bl_k^K(M,J,\Omega_i)\to0$ for every fixed $k\ge1$.
\end{enumerate}
\end{proposition}

\begin{proof}
Let $\pi_j\colon M\to\Sigma_j$ be the projections and fix a compatible metric $h_j$ of area one on each $\Sigma_j$. A split class has the form
\[
 \Omega=\sum_{j=1}^n A_j\pi_j^*[\omega_{h_j}],\qquad A_j>0.
\]
Since $V_\Omega=\prod_{j=1}^n A_j=1$, the volume of each fiber of $\pi_j$ is $\prod_{\ell\ne j}A_\ell=A_j^{-1}$. Choosing $j$ with $A_j=A_{\max}:=\max_\ell A_\ell$ and applying \eqref{fiberupper} to $\pi_j$, we obtain
\[
 \bl_k^K(M,J,\Omega)\le
 \frac{\max_\ell\lambda_k^c(\Sigma_\ell)}{A_{\max}}.
\]
For the lower bound, the product metric $g=\bigoplus_{j=1}^n A_jh_j$ belongs to $\K_\Omega(M,J)$. The spectrum of a Riemannian product gives
\[
 \bl_k^K(M,J,\Omega)\ge\lambda_1(g)
 =\min_j\frac{\lambda_1(h_j)}{A_j}
 \ge\frac{\min_j\lambda_1(h_j)}{A_{\max}}.
\]
The classes $\pi_j^*[\omega_{h_j}]$ are linearly independent, as is seen by restricting to each factor. Hence $A_{\max}$ is the maximum norm of the coordinates of $\Omega$ in this basis of the split subspace. Equivalence of norms on this subspace gives the desired bounds, from which the equivalence of (i)--(iii) follows.
\end{proof}

\begin{remark}
Proposition~\ref{split_decay} gives a partial converse to the necessary condition for spectral degeneration in Theorem~\ref{FNpositive}. The restriction to split classes is essential even on $E\times E$. Indeed, the unit-volume classes in Example~\ref{aut_example} have norms tending to infinity, yet their entire K\"ahler spectrum is constant since they are related by biholomorphisms.
\end{remark}

\section{K\"ahler--Einstein manifolds and Hermitian symmetric spaces}\label{sec:KE}

\subsection{The anticanonical class and volume normalization}
Let $(M,J)$ be Fano and write $\alpha=c_1(M,J)$. If $M$ admits a K\"ahler--Einstein metric $g$, we can rescale it so that $\operatorname{Ric}_g=g$. Then $[\omega_g]=2\pi\alpha$. The classical eigenvalue estimate and the characterization of equality by holomorphic vector fields (see \cite[Proposition~3.1]{AJK}) give $\lambda_1(g)\ge2$, with equality precisely when $M$ admits a nonzero holomorphic vector field. Thus, by Proposition~\ref{properties}(ii),
\[
 \lambda_k^K(M,J,\alpha)\ge\lambda_1^K(M,J,\alpha)
 \ge 2\pi\lambda_1(g)\ge4\pi,\qquad k\ge1.
\]
The bound is strict if the automorphism group is discrete. Note that the equality $\lambda_1(g)=2$ does not by itself imply that $g$ maximizes $\lambda_1$ in its K\"ahler class.

The preceding estimate concerns one ray. To decide whether the volume-normalized spectrum can tend to zero along other rays, we can combine Theorems~\ref{FNvanish} and~\ref{FNpositive} with the structure of the nef cone. This argument applies to all Fano manifolds.

\begin{proof}[Proof of Theorem~\ref{fano_vanish}]
Theorem~\ref{FNpositive} gives (i)$\Rightarrow$(iii). For (iii)$\Rightarrow$(iv), recall that a smooth Fano variety is a Mori dream space \cite[Corollary~1.3.1 in the arXiv version]{BCHM}. In particular its nef cone is generated by finitely many semiample divisor classes \cite{HK}. This describes the entire nef cone in $H^{1,1}(M,\mathbb R)$, since Kodaira vanishing gives $H^2(M,\mathcal O_M)=0$ and the exponential sequence then gives surjectivity of $c_1\colon\operatorname{Pic}(M)\to H^2(M,\mathbb Z)$.

Write $\eta=\sum_j t_j\eta_j$ with $t_j\ge0$ and $\eta_j$ nonzero semiample generators. Choose $j$ with $t_j>0$. Mixed intersections of nef classes are nonnegative by approximation by K\"ahler classes. Hence
\[
 0=\langle\eta^n,[M]\rangle\ge t_j^n\langle\eta_j^n,[M]\rangle\ge0.
\]
By semiampleness, some positive multiple $m\eta_j$ equals $\phi^*c_1(\mathcal O(1))$ for the morphism $\phi\colon M\to\mathbb{CP}^N$ defined by a base point free linear system. Since $\eta_j\ne0$, the map is nonconstant. If it had rank $n$ at some point, $(\phi^*\omega_{\mathrm{FS}})^n$ would be positive on an open set and nonnegative everywhere, contradicting $\langle\eta_j^n,[M]\rangle=0$. Thus $Y=\phi(M)$ has the required dimension. Conversely, composing the map in (iv) with a projective embedding of $Y$ gives a map of intermediate generic rank. Now Theorem~\ref{FNvanish} gives (ii), which implies (i).
\end{proof}

\subsection{Optimization on Hermitian symmetric spaces}
Let $M=\prod_{i=1}^r M_i$ with the product complex structure $J$, where the $M_i$ are irreducible Hermitian symmetric spaces of compact type. Set $n_i=\dim_{\mathbb C}M_i$, $n=\sum_i n_i$ and $\alpha_i=\pi_i^*c_1(M_i)$, where $\pi_i$ is the projection onto $M_i$. Each factor has $b_1=0$ and $b_2=1$. Indeed, averaging over the connected isometry group gives invariant representatives of real cohomology classes. The isotropy representation has no fixed vectors, and every invariant real $(1,1)$-form is a multiple of the symmetric K\"ahler form by irreducibility. The factors are Fano, so $H^{2,0}(M_i)=0$. By the K\"unneth formula and restriction to the factors, the K\"ahler classes are exactly the sums $\sum_i a_i\alpha_i$ with all $a_i>0$.

For $\Omega=\sum_i a_i\alpha_i$ and $\beta=\sum_i b_i\alpha_i$, put
\[
 P_\beta(\Omega)=\lambda_1^K(M,J,\Omega)\,L_\beta(\Omega),
 \qquad D_\beta=\langle\beta^n,[M]\rangle^{1/n}.
\]
Since $P_\beta$ is constant on rays, we may impose $\max_i a_i=1$.

\begin{proof}[Proof of Theorem~\ref{symmetric_opt}]
We first specialize the estimate of Biliotti and Ghigi \cite[Theorem~96 in the arXiv version]{BG} to the projections $\pi_i$. Surjectivity ensures that no nonzero anticanonical section on $M_i$ vanishes identically on the image. Thus every $g\in\K_\Omega(M,J)$ satisfies
\[
 \lambda_1(g)\le\frac{4\pi n}{n_i}
 \frac{\langle\alpha_i\smile\Omega^{n-1},[M]\rangle}
 {\langle\Omega^n,[M]\rangle}.
\]
The product formula gives
\[
 \langle\Omega^n,[M]\rangle
 = n!\prod_{i=1}^r
 \frac{a_i^{n_i}\langle c_1(M_i)^{n_i},[M_i]\rangle}{n_i!}.
\]
Differentiating its logarithm with respect to $a_i$ gives
\[
 n\frac{\langle\alpha_i\smile\Omega^{n-1},[M]\rangle}
 {\langle\Omega^n,[M]\rangle}=\frac{n_i}{a_i}.
\]
Consequently $\lambda_1(g)\le4\pi/a_i$ for each $i$. For the reverse bound choose the symmetric metrics $g_i$ in $c_1(M_i)$. They have $\lambda_1(g_i)=4\pi$ by the equality case above, since the isometry groups act transitively by holomorphic transformations. The product $\bigoplus_i a_i g_i$ attains the bound, so
\begin{equation}\label{symmetric_spectrum}
 \lambda_1^K(M,J,\Omega)=\frac{4\pi}{\max_i a_i}.
\end{equation}
For two factors, Narita discusses extremality under variations within the class in \cite[Example~2.16 in the arXiv version]{Narita}.

Applying the logarithmic derivative formula at $\beta$ and using linearity in $\Omega$ gives
\[
 P_\beta(\Omega)=\frac{4\pi D_\beta}{n}
 \frac{\sum_i(n_i/b_i)a_i}{\max_i a_i}.
\]
All weights $n_i/b_i$ are positive, so the maximum requires every $a_i=1$. This gives the ray of $\sum_i\alpha_i=c_1(M)$, represented by the product of the $g_i$. On the compact closure of the normalized slice, the minimum requires exactly one nonzero coordinate, equal to one, with smallest weight. Each such point is approached by taking the other coordinates equal to $\varepsilon\to0^+$. This proves \eqref{symmetric_inf} and nonattainment for $r>1$. The maximum is
\begin{equation}\label{symmetric_sup}
 \max_{\Omega\in\mathcal K(M,J)}P_\beta(\Omega)
 =\frac{4\pi D_\beta}{n}\sum_i\frac{n_i}{b_i}.
\end{equation}
\end{proof}

The proof also describes all possible limits of minimizing sequences on the slice $\max_i a_i=1$. By continuity on its compact closure, every accumulation point is one of the classes $\alpha_j$ with $n_j/b_j=\min_i n_i/b_i$, and each such class occurs as a limit.

For the canonical reference class $\alpha=c_1(M)$ we obtain
\[
 I_{1,\alpha}^K(M,J)=4\pi\langle\alpha^n,[M]\rangle^{1/n}
 \frac{\min_i n_i}{n},\qquad
 \frac{I_{1,\alpha}^K(M,J)}{P_\alpha(\alpha)}
 =\frac{\min_i n_i}{n}.
\]
Thus the K\"ahler--Einstein ray also minimizes $P_\alpha$ precisely when $r=1$. If $r>1$, projection onto any factor gives $I_k^K(M,J)=0$ for every $k\ge1$ by Theorem~\ref{fano_vanish}.

\begin{example}\label{quadric_product}
Let $X=Q^3\subset\mathbb{CP}^4$ be a smooth quadric and let $Y=\mathbb{CP}^1\times\mathbb{CP}^2$. Both have anticanonical degree $54$. To see this, let $H$ be the restriction to $X$ of the hyperplane class of $\mathbb{CP}^4$. By the adjunction formula, $c_1(X)=(5-2)H=3H$. Since three general hyperplanes in $\mathbb{CP}^4$ intersect in a line meeting $X$ in two points, we get
\[
 \langle c_1(X)^3,[X]\rangle=3^3\langle H^3,[X]\rangle
 =27\cdot 2=54.
\]
On $Y$, let $H_1$ and $H_2$ be the pullbacks of the hyperplane classes of the first and second factors, respectively. The splitting of the tangent bundle gives $c_1(Y)=2H_1+3H_2$. Since $H_1^2=H_2^3=0$ and $\langle H_1H_2^2,[Y]\rangle=1$, we obtain
\[
 \langle c_1(Y)^3,[Y]\rangle
 =\langle(2H_1+3H_2)^3,[Y]\rangle
 =3\cdot 2\cdot 3^2=54.
\]
By \eqref{symmetric_spectrum}, the first K\"ahler eigenvalue in the anticanonical class is $4\pi$ on both manifolds. Its volume-normalized value is therefore $4\pi\sqrt[3]{54/3!}=4\pi\sqrt[3]{9}$.

Since $h^{1,1}(X)=1$, Corollary~\ref{h11} gives the same value for $I_1^K(X,J_X)$. On $Y$, projection onto $\mathbb{CP}^1$ gives vanishing by Theorem~\ref{fano_vanish}. Thus
\[
 I_1^K(X,J_X)=4\pi\sqrt[3]{9},\qquad I_1^K(Y,J_Y)=0.
\]
For the mixed normalization, $X$ is irreducible and the smallest factor of $Y$ has complex dimension one. Hence \eqref{symmetric_inf} gives
\[
 I_{1,c_1(X)}^K(X,J_X)=12\pi\sqrt[3]{2},\qquad
 I_{1,c_1(Y)}^K(Y,J_Y)=4\pi\sqrt[3]{2}.
\]
This example shows that both K\"ahler Friedlander--Nadirashvili invariants distinguish K\"ahler--Einstein manifolds having the same anticanonical volume and the same first K\"ahler eigenvalue in the anticanonical class.
\end{example}

\section{Friedlander--Nadirashvili conjectures in K\"ahler geometry}\label{sec:FNconjectures}

\subsection{The universality question}
Recall that the conformal invariants in \cite{KM} are obtained by minimizing over all conformal classes on the underlying smooth surface. In complex dimension one, our invariants with fixed complex structure coincide with the conformal spectrum, by Theorem~\ref{mixed_positive}. Thus the statement of \cite[Theorem~1.4]{KM} for orientable surfaces is recovered by taking an additional infimum over complex structures on the surface. In higher dimensions, by contrast, even at the level of a fixed complex manifold the mixed-intersection invariants retain information about the reference ray. We illustrate this dependence on a product of projective lines.

\begin{proof}[Proof of Corollary~\ref{mixed_product_spheres}]
For the first eigenvalue we specialize Theorem~\ref{symmetric_opt} to the case of projective lines. Here $\alpha_i=2H_i$ and $n_i=1$ for every factor. Thus the coefficients of $\beta$ in the basis $\{\alpha_i\}$ are $b_i/2$. Since $H_i^2=0$ and $\langle H_1\smile\cdots\smile H_n,[M]\rangle=1$, we obtain
\[
 \langle\beta^n,[M]\rangle=n!\prod_i b_i,\qquad
 \min_i\frac{1}{b_i/2}=\frac{2}{\max_i b_i}.
\]
Substitution in \eqref{symmetric_inf} proves \eqref{mixed_spheres_first}, and nonattainment follows since $n\ge2$.

Write $J=J_{\mathrm{prod}}$. Since $H^1(\mathbb{CP}^1,\mathbb R)=0$, the K\"unneth formula gives $H^2(M,\mathbb R)=\bigoplus_i\mathbb R H_i$. For a K\"ahler class $\Omega=\sum_i a_iH_i$, the coefficients $a_i$ are the areas of the coordinate lines. By Theorem~\ref{product} applied to the projection onto each factor and the identity $\lambda_k^c(\mathbb{CP}^1)=8\pi k$ from \cite{KNPP},
\begin{equation}\label{sphere_mult_upper}
 \lambda_k^K(M,J,\Omega)\le\frac{8\pi k}{\max_i a_i}.
\end{equation}
Since the coefficients of $\Omega$ in the basis $\{\alpha_i\}$ are $a_i/2$, \eqref{symmetric_spectrum} gives
\begin{equation}\label{sphere_mult_first}
 \lambda_1^K(M,J,\Omega)=\frac{8\pi}{\max_i a_i},\qquad
 \lambda_k^K(M,J,\Omega)\le k\lambda_1^K(M,J,\Omega).
\end{equation}
Multiplying the inequality by $L_\beta(\Omega)$ and taking infima proves the upper bound in \eqref{mixed_spheres_bounds}. The lower bound follows from monotonicity.
\end{proof}

\begin{proof}[Proof of Corollary~\ref{mixed_not_universal}]
On $M=(\mathbb{CP}^1)^n$ with $J=J_{\mathrm{prod}}$, for $t\ge1$ take $\beta_t=tH_1+H_2+\cdots+H_n$. By Corollary~\ref{mixed_product_spheres},
\[
 0<I_{k,\beta_t}^K(M,J)\le
 \frac{8\pi k(n!)^{1/n}}{n}\,t^{-(n-1)/n}\longrightarrow0
 \quad\text{as }t\to+\infty.
\]
Since $I_{k,[\omega_{\mathrm{FS}}]}^K(\mathbb{CP}^n,J_{\mathrm{std}})$ is positive by Theorem~\ref{mixed_positive}, this proves the strict inequality \eqref{mixed_not_universal_eq} for sufficiently large $t$ and establishes the desired infimum over reference classes.
\end{proof}

\begin{remark}\label{mixed_min_remark}
For any $j$ with $b_j=\max_i b_i$, a minimizing sequence is given by
\begin{equation}\label{mixed_min_sequence}
 \Omega_\varepsilon=H_j+\varepsilon\sum_{i\ne j}H_i,\qquad
 \varepsilon\to0^+.
\end{equation}
On the slice $L_\beta=1$ of Theorem~\ref{mixed_positive} the rescaled classes tend to $H_j/L_\beta(H_j)$. By the proof of Theorem~\ref{symmetric_opt} these are all possible limits of convergent minimizing sequences on this slice.
\end{remark}

\subsection{Failure of smooth cobordism invariance}
For Fano manifolds we use the canonical reference class $c_1(M)$, so that the choice of the reference ray is no longer arbitrary. Theorem~\ref{mixed_cobordism} shows that even with this restriction one cannot extend the cobordism conjecture of \cite{KM} directly to the mixed-intersection invariants.

\begin{proof}[Proof of Theorem~\ref{mixed_cobordism}]
Choose odd $n\ge3$ with $n+1\ge2k$ and put $M=(\mathbb{CP}^1)^n$, $N=\mathbb{CP}^n$. For the standard product complex structure on $M$ we have $c_1(M)=2\sum_{i=1}^nH_i$. Hence Corollary~\ref{mixed_product_spheres} gives
\begin{equation}\label{cobordism_product_bound}
 I_{k,c_1(M)}^K(M,J_M)\le
 k I_{1,c_1(M)}^K(M,J_M)=\frac{8\pi k(n!)^{1/n}}{n}<8\pi k.
\end{equation}
For $N=\mathbb{CP}^n$ the K\"ahler cone is a single ray. In particular, by Remark~\ref{mixed_one_ray},
\begin{equation}\label{cobordism_projective_bound}
 I_{k,c_1(N)}^K(N,J_N)\ge I_{1,c_1(N)}^K(N,J_N)=4\pi(n+1).
\end{equation}
The choice of $n$ therefore implies \eqref{mixed_cobordism_eq}.

Finally, both $M$ and $N$ are null-cobordant in oriented smooth cobordism. Indeed,
\[
 M\cong(\mathbb S^2)^n=\partial\bigl(D^3\times(\mathbb S^2)^{n-1}\bigr),
\]
and $N=\mathbb{CP}^n$ is an oriented boundary for odd $n$ by \cite[Section~1.1, pp.~2--3]{HBJ}. This completes the proof.
\end{proof}

\begin{remark}\label{mixed_cobordism_range}
The condition $n+1\ge 2k$ in Theorem~\ref{mixed_cobordism} can be relaxed. Indeed, for odd $n\ge3$, \eqref{cobordism_product_bound} and \eqref{cobordism_projective_bound} imply the strict inequality \eqref{mixed_cobordism_eq} whenever
\[
 k<\frac{n(n+1)}{2(n!)^{1/n}}.
\]
By Stirling's formula, the right-hand side is asymptotic to $en/2$ as $n\to\infty$. For $n=3$ it equals $6/\sqrt[3]{6}>3$. Thus the oriented null-cobordant Fano threefolds $(\mathbb{CP}^1)^3$ and $\mathbb{CP}^3$ have distinct mixed-intersection Friedlander--Nadirashvili invariants with the canonical Fano reference ray for each $k=1,2,3$.
\end{remark}

The preceding results contrast with the behaviour of the conformal invariants on orientable surfaces: in the K\"ahler problem, degeneration of classes may preserve information about the reference ray and the boundary of the K\"ahler cone, even when the reference ray is canonically determined by $J$. We stress that Theorem~\ref{mixed_cobordism} concerns smooth cobordism. It does not settle the question of invariance under a finer bordism relation which incorporates a stable complex structure or a polarization.

\subsection{Variation of the complex structure}\label{sec:varJ}
We now fix a closed connected oriented smooth manifold $M^{2n}$. Let $\mathcal J_K(M)$ be the set of integrable complex structures on $M$ which induce the given orientation and admit a K\"ahler metric. We assume that this set is nonempty. For $k\geq1$ put
\begin{equation}\label{varyJ}
 \mathcal I_k^K(M):=\inf_{J\in\mathcal J_K(M)}I_k^K(M,J),
 \qquad
 \mathcal S_k^K(M):=\sup_{J\in\mathcal J_K(M)}I_k^K(M,J).
\end{equation}
Both quantities are invariants of the oriented diffeomorphism type of $M$. Indeed, an orientation-preserving diffeomorphism induces a bijection of the sets of admissible complex structures by pullback and is biholomorphic for the corresponding structures. The claim then follows from Proposition~\ref{properties}(iii) and \eqref{FNK}. We allow the value $+\infty$ for the supremum. In particular, the supremum in \eqref{varyJ} is taken after the infimum over classes,
\[
 \mathcal S_k^K(M)=\sup_{J\in\mathcal J_K(M)}
 \inf_{\Omega\in\mathcal K(M,J)}
 \sup_{g\in\K_\Omega(M,J)}\bl_k(g).
\]

For the mixed-intersection normalization, fix a class $\beta\in H^2(M,\mathbb R)$ such that
\[
 \mathcal J_K(M,\beta):=
 \{J\in\mathcal J_K(M)\mid\beta\in\mathcal K(M,J)\}\ne\varnothing.
\]
Define
\begin{equation}\label{varyJbeta}
\begin{aligned}
 \mathcal I_{k,\beta}^K(M)&:=\inf_{J\in\mathcal J_K(M,\beta)}
 I_{k,\beta}^K(M,J),\\
 \mathcal S_{k,\beta}^K(M)&:=\sup_{J\in\mathcal J_K(M,\beta)}
 I_{k,\beta}^K(M,J).
\end{aligned}
\end{equation}
By Theorem~\ref{mixed_positive} these are invariants of the oriented manifold endowed with the ray $\mathbb R_{>0}\beta$. Taking the infimum in \eqref{mixed_relation} over $J$ and interchanging the two infima over admissible pairs $(J,\beta)$ gives
\[
 \inf_{\beta:\,\mathcal J_K(M,\beta)\ne\varnothing}
 \mathcal I_{k,\beta}^K(M)=(n!)^{1/n}\mathcal I_k^K(M).
\]

\begin{proposition}\label{surfaceJ}
For any closed connected oriented surface $\Sigma$ and any $\beta\in H^2(\Sigma,\mathbb R)$ with $\langle\beta,[\Sigma]\rangle>0$,
\begin{align*}
 \mathcal I_k^K(\Sigma)&=\mathcal I_{k,\beta}^K(\Sigma)=8\pi k,\\
 \mathcal S_k^K(\Sigma)&=\mathcal S_{k,\beta}^K(\Sigma)
 =\Lambda_k(\Sigma):=\sup_g\lambda_k(g)|\Sigma|_g,
\end{align*}
where the supremum is taken over all smooth Riemannian metrics on $\Sigma$.
\end{proposition}

\begin{proof}
Every positive class is K\"ahler for every complex structure inducing the given orientation. By Theorem~\ref{mixed_positive}, both invariants for fixed $J$ equal $\lambda_k^c(\Sigma,[J])$. As $J$ varies, $[J]$ ranges over all conformal classes. The infimum is the classical Friedlander--Nadirashvili invariant, which equals $8\pi k$ by \cite[Theorem~1.4]{KM}. Taking the supremum in \eqref{conf} over all conformal classes gives $\Lambda_k(\Sigma)$, which is finite by Korevaar's estimate \cite{Kor}.
\end{proof}

In higher dimensions a single complex structure can force $\mathcal I_k^K(M)$ to vanish. Indeed, if some $J\in\mathcal J_K(M)$ admits a holomorphic map $(M,J)\to\mathbb{CP}^m$ of generic complex rank $r$ with $0<r<n$, then Theorem~\ref{FNvanish} gives
\[
 0\leq\mathcal I_k^K(M)\leq I_k^K(M,J)=0
 \qquad\text{for all }k\geq1.
\]
In particular, for $n\geq2$,
\[
 \mathcal I_k^K((S^2)^n)=\mathcal I_k^K(T^{2n})=0.
\]
For the first example, project $(\mathbb{CP}^1)^n$ onto one factor. For the second, write the torus as a product of elliptic curves and compose the projection onto one factor with a projective embedding of that curve.

\begin{example}\label{ruledJ}
Let $M=S^2\times S^2$ with the product orientation and let $H_1,H_2$ be the pullbacks of the positive integral generators of the two factors. Then
\[
 \mathcal I_k^K(M)=\mathcal S_k^K(M)=0\qquad(k\geq1),
 \qquad
 \mathcal I_{1,H_1+H_2}^K(M)=\mathcal S_{1,H_1+H_2}^K(M)
 =4\pi\sqrt{2}.
\]
Indeed, for any $J\in\mathcal J_K(M)$ choose a K\"ahler class $aH_1+bH_2$. Since its square evaluates to $2ab>0$, after reversing both sphere orientations if necessary, interchanging the factors and rescaling the class, we may assume that it is $tH_1+H_2$ with $t\geq1$. By the classification of compatible complex structures on rational ruled surfaces (see the proof of Lemma~5.3 in the arXiv version of \cite{AGK}), $(M,J)$ is biholomorphic to a Hirzebruch surface $\mathbb F_{2j}$ with $0\leq j<t$. Its projection onto $\mathbb{CP}^1$ gives $I_k^K(M,J)=0$ by Theorem~\ref{FNvanish}.

For $\beta=H_1+H_2$ we have $t=1$, so only $\mathbb F_0=\mathbb{CP}^1\times\mathbb{CP}^1$ occurs. Under any such biholomorphism $\beta$ corresponds to a K\"ahler class with positive integral coefficients $b_1,b_2$ and $2b_1b_2=2$. Hence $b_1=b_2=1$. Formula~\eqref{mixed_spheres_first} now gives the asserted value.
\end{example}

One may also let the reference class depend canonically on $J$. Let $\mathcal J_F(M)$ be the set of $J\in\mathcal J_K(M)$ for which $(M,J)$ is Fano. If this set is nonempty, define
\[
 \mathcal I_k^F(M):=\inf_{J\in\mathcal J_F(M)}I_{k,c_1(M,J)}^K(M,J),
 \qquad
 \mathcal S_k^F(M):=\sup_{J\in\mathcal J_F(M)}I_{k,c_1(M,J)}^K(M,J).
\]
Similarly, on the locus of complex structures with ample canonical bundle one can use $-c_1(M,J)$ as the reference class. In either case naturality of the first Chern class makes the two quantities invariants of the oriented smooth manifold.

Theorem~\ref{mixed_positive} gives positivity and finiteness for each fixed $J$. Uniformity as $J$ varies is a separate issue.
\begin{question}
Is $\mathcal S_k^K(M)$ finite for every $k\geq1$?
\end{question}

\begin{conjecture}\label{uniformJ}
For every pair $(M,\beta)$ with $\mathcal J_K(M,\beta)\ne\varnothing$ and every $k\geq1$ one has
\[
 0<\mathcal I_{k,\beta}^K(M)\leq
 \mathcal S_{k,\beta}^K(M)<+\infty.
\]
\end{conjecture}

Finally, one may ask whether vanishing itself can distinguish complex structures on the same smooth manifold.
\begin{question}
Do there exist $M$, $k\geq1$ and $J_1,J_2\in\mathcal J_K(M)$ such that
\[
 I_k^K(M,J_1)=0\qquad\text{and}\qquad I_k^K(M,J_2)>0?
\]
\end{question}
Such an example would give $\mathcal I_k^K(M)=0<\mathcal S_k^K(M)$. Conversely, to deduce the existence of $J_1$ from $\mathcal I_k^K(M)=0$, one would also have to prove attainment of the infimum over $J$.


\begin{thebibliography}{99}
\bibitem{AGK} M. Abreu, G. Granja, N. Kitchloo, \textit{Compatible complex structures on symplectic rational ruled surfaces}, Duke Math. J. \textbf{148} (2009), 539--600. \arx{math/0610436}.

\bibitem{AJK} V. Apostolov, D. Jakobson, G. Kokarev, \textit{An extremal eigenvalue problem in K\"ahler geometry}, J. Geom. Phys. \textbf{91} (2015), 108--116. \arx{1411.7725}.

\bibitem{AGL} C. Arezzo, A. Ghigi, A. Loi, \textit{Stable bundles and the first eigenvalue of the Laplacian}, J. Geom. Anal. \textbf{17} (2007), 375--386. \arx{math/0511670}.

\bibitem{BG} L. Biliotti, A. Ghigi, \textit{Satake--Furstenberg compactifications, the moment map and $\lambda_1$}, Amer. J. Math. \textbf{135} (2013), 237--274. \arx{1003.2725}.

\bibitem{BLY} J.-P. Bourguignon, P. Li, S.-T. Yau, \textit{Upper bound for the first eigenvalue of algebraic submanifolds}, Comment. Math. Helv. \textbf{69} (1994), 199--207.

\bibitem{CES} B. Colbois, A. El Soufi, \textit{Extremal eigenvalues of the Laplacian in a conformal class of metrics: the \textquotedblleft conformal spectrum\textquotedblright}, Ann. Global Anal. Geom. \textbf{24} (2003), 337--349. \arx{math/0409316}.

\bibitem{FN} L. Friedlander, N. Nadirashvili, \textit{A differential invariant related to the first eigenvalue of the Laplacian}, Int. Math. Res. Not. \textbf{1999} (1999), no. 17, 939--952.

\bibitem{GPSS} B. Guo, D. H. Phong, J. Song, J. Sturm, \textit{Diameter estimates in K\"ahler geometry}, Comm. Pure Appl. Math. \textbf{77} (2024), 3520--3556. \arx{2209.09428}.

\bibitem{HBJ} F. Hirzebruch, T. Berger, R. Jung, \textit{Manifolds and modular forms}, Aspects of Mathematics, E20, Vieweg, Braunschweig, 1992.

\bibitem{KM} M. Karpukhin, V. Medvedev, \textit{On the Friedlander--Nadirashvili invariants of surfaces}, Math. Ann. \textbf{379} (2021), 1767--1805. \arx{1901.09443}.

\bibitem{KNPP} M. Karpukhin, N. Nadirashvili, A. V. Penskoi, I. Polterovich, \textit{An isoperimetric inequality for Laplace eigenvalues on the sphere}, J. Differential Geom. \textbf{118} (2021), 313--333. \arx{1706.05713}.

\bibitem{Kok} G. Kokarev, \textit{Bounds for Laplace eigenvalues of K\"ahler metrics}, Adv. Math. \textbf{365} (2020), 107061. \arx{1801.02276}.

\bibitem{Kor} N. Korevaar, \textit{Upper bounds for eigenvalues of conformal metrics}, J. Differential Geom. \textbf{37} (1993), 73--93.

\bibitem{Liu} H. Liu, \textit{Spectral estimates for compact Riemann surfaces via K\"ahler potentials}, preprint (2026), \arx{2609.14333}.

\bibitem{Med} V. Medvedev, \textit{Degenerating sequences of conformal classes and the conformal Steklov spectrum}, Canad. J. Math. \textbf{74} (2022), 1093--1136. \arx{2004.13776}.

\bibitem{Narita} K. Narita, \textit{Deformation of K\"ahler metrics and an eigenvalue problem for the Laplacian on a compact K\"ahler manifold}, Manuscripta Math. \textbf{175} (2024), 841--864. \arx{2304.06261}.

\bibitem{Yau} S.-T. Yau, \textit{On the Ricci curvature of a compact K\"ahler manifold and the complex Monge--Amp\`ere equation, I}, Comm. Pure Appl. Math. \textbf{31} (1978), 339--411.

\bibitem{Yuan} Y. Yuan, \textit{Upper bounds of the Laplace spectrum on compact K\"ahler manifolds}, preprint (2026), \arx{2609.15593}.
\bibitem{BCHM} C. Birkar, P. Cascini, C. D. Hacon, J. McKernan, \textit{Existence of minimal models for varieties of log general type}, J. Amer. Math. Soc. \textbf{23} (2010), 405--468. \arx{math/0610203}.

\bibitem{HK} Y. Hu, S. Keel, \textit{Mori dream spaces and GIT}, Michigan Math. J. \textbf{48} (2000), 331--348. \mbox{\arx{math/0004017}}.

\bibitem{AHTorus} B. Ammann, E. Humbert, \textit{The first conformal Dirac eigenvalue on 2-dimensional tori}, J. Geom. Phys. \textbf{56} (2006), 623--642. \mbox{\arx{math/0412409}}.

\bibitem{AHSurgery} B. Ammann, E. Humbert, \textit{The spinorial $\tau$-invariant and 0-dimensional surgery}, J. Reine Angew. Math. \textbf{624} (2008), 27--50. \mbox{\arx{math/0607716}}.

\bibitem{ADHSurgery} B. Ammann, M. Dahl, E. Humbert, \textit{Surgery and the spinorial $\tau$-invariant}, Comm. Partial Differential Equations \textbf{34} (2009), 1147--1179. \arx{0710.5673}.

\bibitem{AJDirac} B. Ammann, P. Jammes, \textit{The supremum of conformally covariant eigenvalues in a conformal class}, in \textit{Variational Problems in Differential Geometry}, London Math. Soc. Lecture Note Ser. \textbf{394} (2011), 1--23. \arx{0708.0529}.

\bibitem{BarDirac} C. B\"ar, \textit{Lower eigenvalue estimates for Dirac operators}, Math. Ann. \textbf{293} (1992), 39--46.

\bibitem{MartDirac} P. Martynyuk, \textit{Conformally critical metrics and optimal bounds for Dirac eigenvalues on spin surfaces}, preprint (2026), \arx{2604.14840}.
\end{thebibliography}
\end{document}